\documentclass[11pt,a4paper,reqno]{amsart}

\usepackage[T1]{fontenc}
\usepackage{lmodern}
\usepackage{mathtools,amssymb,mathrsfs}
\usepackage{graphicx,xcolor}
\usepackage{enumitem}
\usepackage[margin=28mm]{geometry}
\usepackage{microtype}
\setlist[enumerate]{label=\textup{(\arabic*)},leftmargin=*,itemsep=2pt}
\allowdisplaybreaks[1]
\usepackage[
colorlinks=true,
linkcolor=blue!60!black,
citecolor=blue!60!black,
urlcolor=blue!60!black
]{hyperref}

\numberwithin{equation}{section}

\theoremstyle{plain}

\newtheorem{theorem}{Theorem}[section]
\newtheorem{lemma}[theorem]{Lemma}
\newtheorem{proposition}[theorem]{Proposition}
\newtheorem{corollary}[theorem]{Corollary}

\theoremstyle{definition}

\theoremstyle{remark}

\newtheorem{remark}[theorem]{Remark}

\newcommand{\Om}{\Omega}
\newcommand{\Ga}{\Gamma}
\newcommand{\al}{\alpha}
\newcommand{\be}{\beta}
\newcommand{\e}{\epsilon}
\newcommand{\de}{\delta}
\newcommand{\ga}{\gamma}

\newcommand{\pt}{\partial}

\newcommand{\iy}{\infty}
\newcommand{\ra}{\rightarrow}

\newcommand{\df}{\,\mathrm{d}}
\newcommand{\f}{\frac}
\newcommand{\mc}{\mathcal}
\newcommand{\mf}{\mathfrak}

\newcommand{\ms}{\mathscr}

\newcommand{\wh}{\widehat}

\newcommand{\mcA}{\mathcal{A}}

\newcommand{\mcH}{\mathcal{H}}
\newcommand{\mcO}{\mathcal{O}}

\newcommand{\mcU}{\mathcal{U}}
\newcommand{\ol}{\overline}
\newcommand{\hra}{\hookrightarrow}
\newcommand{\N}{\mathbb{N}}

\newcommand{\R}{\mathbb{R}}

\newcommand{\la}{\lambda}

\DeclareMathOperator{\Div}{div}
\DeclareMathOperator{\dist}{dist}
\DeclareMathOperator{\supp}{supp}

\begin{document}

\title[Boundary control of a degenerate wave equation]{Nonhomogeneous Dirichlet problems and boundary control for a two-dimensional degenerate wave equation}
\author{Dong-Hui Yang}
\author{Mengze Gu}
\author{Yuanzhi Zhou}

\address[Dong-Hui Yang and Yuanzhi Zhou]{
	School of Mathematics and Statistics,
	Central South University,
	Changsha 410075, P. R. China
}

\address[Mengze Gu]{
	School of Mathematics and Science,
	Changsha Normal University,
	Changsha 410083, P. R. China
}


\date{}
\hypersetup{pdftitle={Nonhomogeneous Dirichlet problems and boundary control for a two-dimensional degenerate wave equation},pdfauthor={Dong-Hui Yang}}
\begin{abstract}
We study the wave equation with diffusion matrix $x_2^\alpha I_2$ on
the unit square, where $0<\alpha<1$. We impose zero Dirichlet data on
the degenerate edge and prescribe the displacement on the other three
edges. We determine the sharp weight for the energy trace, construct
a Dirichlet map by transposition and prove a weighted hidden regularity
estimate. These results give well-posedness in the weak state space
for boundary controls with squared norm weighted by $x_2^{\alpha-1}$.
For this control space, exact controllability fails at every finite
time. A sequence of eigenfunctions concentrates near the degenerate
edge and has vanishing observation after energy normalization.
The top edge alone gives approximate controllability for
$T\geq \f{4}{2-\al}$. We also describe regularized controls by the
Hilbert uniqueness method.

\end{abstract}


\maketitle

\section{Introduction}\label{S1}

Boundary control and stabilization of evolution equations were
developed in the early works of Fattorini \cite{Fattorini1},
Slemrod \cite{Slemrod} and Chen \cite{Chen}, and in the analysis of
hyperbolic boundary inputs \cite{Lasiecka1,Lasiecka2}.
In the 1980s, Lions introduced the Hilbert uniqueness method (HUM)
\cite{HUM}, connecting exact controllability with adjoint
observability through a coercive Hilbert space formulation.
Multiplier, Carleman and semigroup methods are developed in
\cite{Fursikov,Komornik,Weiss}; broader control theory and nonlinear
wave problems are treated in \cite{Coron,Yao,Zuazua}.

Degenerate equations require additional care with energy spaces and
boundary traces. Boundary observability and controllability for
one-dimensional degenerate waves are studied in
\cite{Alabau,Akil,Gueye}, while persistent regional null
controllability is considered in \cite{Zhang}.
Exact controllability is also available for a class of
two-dimensional Grushin equations \cite{Wu}.
Nonhomogeneous problems and HUM criteria under interior degeneracy
are developed in \cite{Yang1}, and approximation methods yield
boundary observability for anisotropic boundary degeneracy
\cite{Yang2} and interior point degeneracy \cite{Yang3}.

For the present isotropic boundary degeneracy $A=x_2^\alpha I_2$,
$0<\alpha<1$, on the unit square, the HUM formulation differs
fundamentally from the classical coercive setting.
Both normal and tangential coefficients vanish along the lower
edge, requiring weighted boundary spaces. Although HUM duality
remains valid, its quadratic form is noncoercive: eigenfunctions
of high horizontal frequency concentrate near the degenerate edge
and have vanishing observation after energy normalization.
Exact controllability therefore fails at every finite time in the
weighted control space considered here. For $T\geq \f{4}{2-\al}$,
we establish approximate controllability from the upper edge alone.
Regularized HUM produces controls whose terminal states converge
to any prescribed target in the weak state space.
By contrast, the parabolic equation with the same diffusion matrix
admits internal null controllability in any positive time
\cite{Yang4}.

Let $\Om=(0,1)^2$, $0<\al<1$ and $T>0$. Write
$\Ga_i^j=\{x\in\partial\Om:x_i=j\}$ for $i=1,2$ and $j=0,1$.
Set $\Ga=\partial\Om-\Ga_2^0$, $Q=\Om\times(0,T)$ and
$\Sigma=\Ga\times(0,T)$. Endpoints of the edges are immaterial for
boundary integrals. We consider the Dirichlet problem
\begin{equation}\label{12.12.1}
 \begin{cases}
  y_{tt}-\Div(x_2^\al\nabla y)=f, &\text{in }Q,\\
  y=u, &\text{on }\Sigma,\\
  y=0, &\text{on }\Ga_2^0\times(0,T),\\
  y(0)=y^0,  y_t(0)=y^1, &\text{in }\Om .
 \end{cases}
\end{equation}
Throughout the paper we write
\begin{equation}\label{12.12.2}
 w=x_2^\al,\quad \mcA y=-\Div(w\nabla y).
\end{equation}
All Hilbert spaces are real. We use the weak state space and the
control space
\begin{equation*}
 \mcH_0=L^2(\Om)\times V_0',\quad
 \mcU_T=L^2(0,T;U_{\beta_*}),\quad
 U_\beta=L^2(\Ga;x_2^\beta\,dS),\quad \beta_*=\al-1 ,
\end{equation*}
where $V_0$ is the completion of $C_c^\iy(\Om)$ in the weighted
energy norm defined in Section~\ref{S2}. The pivot for $V_0'$ is
$L^2(\Om)$. We take $(y^0,y^1)\in\mcH_0$, $f\in L^2(Q)$ and
$u\in\mcU_T$. This includes the more regular data
$(y^0,y^1)\in V\times L^2(\Om)$ and $u\in H^1(\Sigma)$, since the
one-dimensional spatial $H^1$ norm controls the supremum on each
edge and $x_2^{\al-1}$ is integrable there. At the stated weak
regularity the boundary values are understood by transposition.

Nonhomogeneous hyperbolic boundary problems and their formulation in
terms of operator groups have a long history
\cite{Lasiecka1,Weiss}. The Hilbert uniqueness method (HUM)
\cite{HUM} relates exact controllability to a lower bound for an
adjoint observation. For comparison, boundary observability is known
for one-dimensional waves with a weakly degenerate endpoint
\cite{Alabau}, and exact controllability has been established for
a class of two-dimensional Grushin equations \cite{Wu}. In
\eqref{12.12.1} the coefficient of the tangential derivative also
vanishes along the full lower edge. This changes the behaviour of
high horizontal frequencies.

We first prove that the energy trace into $U_\beta$ is bounded
precisely for $\beta\geq\al-1$ (Lemma~\ref{12.12.L1} and
Corollary~\ref{12.12.C1}). The trace range is a proper dense subspace.
Section~\ref{S3} constructs a bounded lifting into $L^2(\Om)$ by
duality. Sections~\ref{S4} and~\ref{S5} then establish well-posedness
in $\mcH_0$. The key estimate for the homogeneous adjoint wave is
\begin{equation*}
 \int_0^T\int_\Ga x_2^{\al+1}\left|\f{\pt\phi}{\pt\nu}\right|^2\,dS\,dt
 \le C_\al(1+T)E_\phi(0).
\end{equation*}
The exponent $\al+1$ comes from the Hilbert adjoint in $U_{\beta_*}$.
The sharp exponent for the spatial trace alone does not determine
the full range of admissible wave controls.

Section~\ref{S6} gives the HUM criteria and regularization. In
Section~\ref{S7} we prove that the reverse estimate fails for every
finite $T$ (Theorem~\ref{12.14.T1}), whereas the observation is
injective for $T\geq \f{4}{2-\al}$ even when restricted to the top edge
(Theorem~\ref{12.14.T2}). The latter bound is sufficient. We do
not claim it is the minimal time for all three edges. Finally,
Section~\ref{S8} compares the multiplier conditions for several
patterns of degeneracy.

\section{Preliminaries}\label{S2}

Hereafter, $C_\al$ (or $c_\al$) and $C_{\al,T}$ (or $c_{\al,T}$) denote generic positive
constants depending only on $\al$ and on $(\al,T)$,
respectively. Their values may vary from line to line.

\subsection{Energy spaces and the Dirichlet operator}\label{S2.1}

Let $C_c^\iy(\Om)$ denote the space of test functions
on $\Om$, and define
\begin{equation*}
  \wh H^1(\Om;w)
  =
  \left\{
  u\in L^2(\Om)\cap H^1_{\mathrm{loc}}(\Om)
  \colon
  \int_\Om w|\nabla u|^2\df x<+\iy
  \right\},
\end{equation*}
equipped with the inner product and the associated norm
\begin{equation*}
  \begin{split}
    (u,v)_{\wh H^1(\Om;w)}
    &=
    \int_\Om
    \left(uv+w\nabla u\cdot\nabla v\right)\df x,\quad
    \|u\|_{\wh H^1(\Om;w)}
    =
    (u,u)_{\wh H^1(\Om;w)}^\f{1}{2}.
  \end{split}
\end{equation*}
Set
\begin{equation*}
  H^1(\Om;w)
  =
  \text{the closure of $C^\iy(\ol\Om)$
    in $\wh H^1(\Om;w)$}.
\end{equation*}

For any two nonempty subsets $A,B$ of $\R^2$, denote $\dist(A,B)=\inf_{a\in A,\,b\in B}|a-b|$.
We introduce the space of smooth functions vanishing
near the degenerate boundary $\Ga_2^0$ by
\begin{equation*}
  \mf{D}(\Om)
  =
  \left\{
  u\in C^\iy(\ol\Om)\colon
  \mbox{there exists $\de=\de(u)>0$ such that }
  \dist(\supp u,\Ga_2^0)\geq\de
  \right\}.
\end{equation*}
Clearly,
\begin{equation*}
  C_c^\iy(\Om)
  \subset \mf{D}(\Om)
  \subset C^\iy(\ol\Om).
\end{equation*}
We then define
\begin{equation*}
  \begin{split}
    V_0
    &=\mbox{the closure of }C_c^\iy(\Om)
    \mbox{ in }H^1(\Om;w),\\
    V
    &=\mbox{the closure of }\mf{D}(\Om)
    \mbox{ in }H^1(\Om;w).
  \end{split}
\end{equation*}

Clearly,
\begin{equation*}
  V_0\subset V\subset H^1(\Om;w),
\end{equation*}
and all these inclusions are continuous.

Furthermore, we define the domain of the operator
$\mcA$ by
\begin{equation*}
  D(\mcA)
  =
  \left\{
  u\in V\colon
  \mcA u\in L^2(\Om)
  \text{ in the sense of distributions}
  \right\},
\end{equation*}
endowed with the graph norm
\begin{equation*}
  \|u\|_{D(\mcA)}
  =
  \left(
  \|u\|_V^2+\|\mcA u\|_{L^2(\Om)}^2
  \right)^\f{1}{2}.
\end{equation*}

We also introduce the homogeneous Dirichlet realization
$\mcA_0$ of $\mcA$ in $L^2(\Om)$ by
\begin{equation*}
  \begin{split}
    D(\mcA_0)
    &=
    D(\mcA)\cap V_0=
    \left\{
    u\in V_0\colon
    \mcA u\in L^2(\Om)
    \text{ in the sense of distributions}
    \right\},\\
    \mcA_0u&=\mcA u,\text{ for all } u\in D(\mcA_0).
  \end{split}
\end{equation*}
The space $D(\mcA_0)$ is endowed with the graph norm
inherited from $D(\mcA)$.

These are Hilbert spaces. Indeed, a Cauchy sequence in
$\wh H^1(\Om;w)$ converges in $L^2(\Om)$ and in $H^1$ on each
compactly contained subdomain. Its limiting weighted gradient is
therefore $w^\f{1}{2}$ times the distributional gradient of the limit.
The three spaces defined by closure are complete. Closedness of the two
operator graphs in $V\times L^2(\Om)$ follows by testing against
$C_c^\iy(\Om)$. For now, $V$ carries the inherited norm.

\begin{lemma}\label{11.15.L1}
  For each $u\in V $, we have
  \begin{equation}\label{11.15.4}
    \int_\Om x_2^{\al-2}u^2\df x\leq \f{4}{(1-\al)^2}\int_\Om x_2^\al |\pt_{x_2}u|^2\df x\leq \f{4}{(1-\al)^2}\int_\Om w|\nabla u|^2\df x.
  \end{equation}
\end{lemma}

\begin{proof}
For $u\in\mf D(\Om)$, put $I=\int_\Om x_2^{\al-2}u^2\,dx$.
Integration by parts in $x_2$ gives
\begin{equation*}
 (1-\al) I
 =-\int_0^1 |u(x_1,1)|^2\,dx_1
   +2\int_\Om x_2^{\al-1}u\,\pt_{x_2}u\,dx
 \leq 2I^\f{1}{2}\left(\int_\Om x_2^\al|\pt_{x_2}u|^2\,dx\right)^{1/2}.
\end{equation*}
The lower endpoint contributes zero. This proves \eqref{11.15.4} on
$\mf D(\Om)$. Approximation in $V$ and Fatou's lemma applied along an
almost everywhere convergent subsequence give the general case.
\end{proof}

\begin{remark}\label{11.15.R1}
  Since $x_2 \in (0,1)$ and $\al \in (0,1)$, we have $1 \leq x_2^{\al-2}$ in $\Om$. By Lemma~\ref{11.15.L1}, for each $u \in V $, it holds that
  \begin{equation}\label{11.15.10}
    \int_\Om u^2 \df x \leq \f{4}{(1-\al)^2}\int_\Om x_2^\al |\pt_{x_2}u|^2 \df x \leq \f{4}{(1-\al)^2}\int_\Om w|\nabla u|^2 \df x.
  \end{equation}
  This is the weighted Poincar\'e inequality in $V $. Consequently, the seminorm $\left(\int_\Om w|\nabla u|^2 \df x\right)^{\f{1}{2}}$ is equivalent to the full norm $\|\cdot\|_{H^1(\Om;w)}$ on $V $. Hereafter, we equip $V $ with the equivalent norm
  \begin{equation*}
    \|u\|_{V } := \left(\int_\Om w|\nabla u|^2 \df x\right)^{\f{1}{2}}.
  \end{equation*}
\end{remark}

\begin{lemma}\label{11.15.L2}
  The embedding $V \hra L^2(\Om)$ is compact.
\end{lemma}

\begin{proof}
For $0<\delta<1$ put $\Om_\delta=(0,1)\times(\delta,1)$.
A sequence bounded in $V$ is bounded in $H^1(\Om_\delta)$ since
$w\geq\delta^\al$ there. By the Rellich-Kondrachov theorem and a
diagonal argument with $\delta=\f{1}{k}$, $k\geq2$, one subsequence is
Cauchy in $L^2(\Om_\delta)$ for every $\delta>0$ less than one.
For the omitted strip, \eqref{11.15.4} gives
\begin{equation*}
 \int_{\Om-\Om_\delta}|u|^2\,dx
 \leq \delta^{2-\al}\int_\Om x_2^{\al-2}|u|^2\,dx
 \leq \frac{4\delta^{2-\al}}{(1-\al)^2}\|u\|_V^2 .
\end{equation*}
Applying this to differences and then letting $\delta$ decrease to
zero proves that the subsequence is Cauchy in $L^2(\Om)$.
\end{proof}

\begin{lemma}\label{11.16.L1}
  The embedding $V  \hra W^{1,1}(\Om)$ is continuous.
\end{lemma}

\begin{proof}
The weighted Poincar\'e inequality gives $\|u\|_{L^1}\leq
\|u\|_{L^2}\leq C_\al\|u\|_V$. For $u\in\mf D(\Om)$, Cauchy-Schwarz
also gives
\begin{equation*}
 \|\nabla u\|_{L^1(\Om)}
 \leq \left(\int_\Om x_2^{-\al}\,dx\right)^\f{1}{2} 
      \|u\|_V=(1-\al)^{-\f{1}{2}}\|u\|_V.
\end{equation*}
Density in $V$ and completeness of $W^{1,1}(\Om)$ give the claim.
The limit agrees with $u$ in $L^1$. Continuity of the $W^{1,1}$
trace also shows that every $u\in V$ has zero trace on $\Ga_2^0$.
\end{proof}

We introduce the bilinear form
\begin{equation}\label{12.13.1}
  a(u,v)=\int_\Om w\nabla u\cdot\nabla v\df x,  \text{ for all }u,v\in V.
\end{equation}
By Remark~\ref{11.15.R1}, $a$ is an inner product on $V$ and
$\|u\|_V^2=a(u,u)$.

\begin{remark}\label{12.13.R3}
  The restriction of $a$ to $V_0$ is closed, symmetric and densely
  defined on $L^2(\Om)$. For $u\in V_0$ and $f\in L^2(\Om)$, the
  distributional identity $\mcA u=f$ is equivalent, by density of
  $C_c^\iy(\Om)$ in $V_0$, to
  \begin{equation*}
       a(u,v)=(f,v)_{L^2(\Om)}, \mbox{ for all }v\in V_0.
  \end{equation*}
  Thus the operator associated with this form is precisely $\mcA_0$.
  The representation theorem for closed forms gives self-adjointness,
  positivity and the square-root identity below. By \eqref{11.15.10}
  and Lax-Milgram, $\mcA_0^{-1}$ maps $L^2(\Om)$ boundedly into
  $V_0$. Lemma~\ref{11.15.L2} gives compactness of the inverse in
  $L^2(\Om)$. Hence the spectrum of $\mcA_0$
  consists of a sequence of positive eigenvalues
  \begin{equation*}
    0<\la_1^0\leq\la_2^0\leq\la_3^0
    \leq\cdots,\quad
    \la_n^0\ra+\iy \mbox{ as }n\ra+\iy,
  \end{equation*}
  counted with multiplicities. Moreover, by the
  weighted Hardy inequality, we have
  \begin{equation*}
    \la_1^0
    =\min_{u\in V_0-\{0\}}
    \f{a(u,u)}{\|u\|_{L^2(\Om)}^2}
    \geq\f{(1-\al)^2}{4}.
  \end{equation*}
  Let $\{\Phi_n^0\}_{n\in\N^*}$ be the corresponding
  orthonormal basis of $L^2(\Om)$ consisting of
  eigenfunctions of $\mcA_0$, that is,
  \begin{equation*}
    \mcA_0\Phi_n^0=\la_n^0\Phi_n^0,
    \quad n\in\N^*.
  \end{equation*}

  For each $s \geq0$, we define
  \begin{equation*}
    D(\mcA_0^s )
    =
    \left\{
    u\in L^2(\Om)\colon
    \sum_{n=1}^{\iy}
    (\la_n^0)^{2s }
    |(u,\Phi_n^0)_{L^2(\Om)}|^2<+\iy
    \right\},
  \end{equation*}
  and define the fractional power of $\mcA_0$ by
  \begin{equation*}
    \mcA_0^s  u
    =
    \sum_{n=1}^{\iy}
    (\la_n^0)^s
    (u,\Phi_n^0)_{L^2(\Om)}\Phi_n^0,
    \quad u\in D(\mcA_0^s ).
  \end{equation*}
  The space $D(\mcA_0^s )$ is a Hilbert space
  endowed with the inner product
  \begin{equation*}
    \begin{split}
      (u,v)_{D(\mcA_0^s )}
      &=
      \sum_{n=1}^{\iy}
      (\la_n^0)^{2s }
      (u,\Phi_n^0)_{L^2(\Om)}
      (v,\Phi_n^0)_{L^2(\Om)} =
      (\mcA_0^s  u,
      \mcA_0^s  v)_{L^2(\Om)}
    \end{split}
  \end{equation*}
  and the associated norm
  \begin{equation*}
    \|u\|_{D(\mcA_0^s )}
    =
    (u,u)_{D(\mcA_0^s )}^\f{1}{2}
    =
    \|\mcA_0^s  u\|_{L^2(\Om)}.
  \end{equation*}
  In particular,
  \begin{equation*}
    D(\mcA_0^0)=L^2(\Om),\quad
    D(\mcA_0^\f{1}{2})=V_0,\quad
    D(\mcA_0^1)=D(\mcA_0).
  \end{equation*}
  Moreover,
  \begin{equation*}
    (\mcA_0^\f{1}{2}u,
    \mcA_0^\f{1}{2}v)_{L^2(\Om)}
    =a(u,v),  \text{ for all }u,v\in V_0.
  \end{equation*}
\end{remark}

\subsection{The sharp weighted trace inequality}\label{S2.2}

We first consider the right edge, where the weight vanishes at the lower endpoint.

\begin{lemma}\label{12.12.L1}
  Let $\al\in(0,1)$ and $\be\in\R$.
  Then the weighted trace inequality
  \begin{equation}\label{12.12.3}
    \int_0^1 x_2^\be |u(1,x_2)|^2\df x_2
    \leq C\int_\Om w|\nabla u|^2\df x,  \text{ for all }u\in V,
  \end{equation}
  holds for some positive constant $C$ if and only if
  $\be\geq\al-1$. Moreover, if $\be\geq\al-1$,
  the constant $C$ can be chosen to depend only on $\al$.
\end{lemma}

\begin{proof}
  \emph{Sufficiency.}
  For any $u\in\mf{D}(\Om)$, we have
  \begin{equation*}
    |u(1,x_2)|^2=\int_0^1\f{\pt}{\pt x_1}\left( x_1 u^2\right)\df x_1
    =\int_0^1\left(|u|^2+2x_1uu_{x_1}\right)\df x_1.
  \end{equation*}
  Consequently, by Young's inequality,
  \begin{equation*}
    \begin{split}
      \int_0^1 x_2^{\al-1}|u(1,x_2)|^2\df x_2 &=\int_\Om x_2^{\al-1}|u|^2\df x
      +2\int_\Om x_1x_2^{\al-1}uu_{x_1}\df x \\
      &\leq 2\int_\Om x_2^{\al-2}|u|^2\df x
      +\int_\Om x_2^\al|u_{x_1}|^2\df x.
    \end{split}
  \end{equation*}
  It follows from the weighted Hardy inequality \eqref{11.15.4} that
  \begin{equation*}
    \begin{split}
      &\int_0^1 x_2^{\al-1}|u(1,x_2)|^2\df x_2\leq \f{8}{(1-\al)^2}
      \int_\Om x_2^\al|u_{x_2}|^2\df x
      +\int_\Om x_2^\al|u_{x_1}|^2\df x\leq \f{8}{(1-\al)^2}
      \int_\Om w|\nabla u|^2\df x.
    \end{split}
  \end{equation*}
  Since $\be\geq\al-1$, we have
  $x_2^\be\leq x_2^{\al-1}$ for all $x_2\in(0,1)$.
  Hence,
  \begin{equation*}
    \int_0^1 x_2^\be|u(1,x_2)|^2\df x_2
    \leq \f{8}{(1-\al)^2}
    \int_\Om w|\nabla u|^2\df x.
  \end{equation*}
  By the density of $\mf{D}(\Om)$ in $V$,
  the trace operator admits a unique continuous
  extension to $V$, and \eqref{12.12.3} follows.

  \emph{Necessity.}
  Choose $\eta\in C_c^\iy(-1,1)$ and
  $\zeta\in C_c^\iy(1,2)$ such that
  $\eta(0)=1$ and $\zeta\not\equiv0$.
  For any $\e\in(0,\f{1}{2})$, set
  \begin{equation*}
    u_\e(x_1,x_2)
    =\eta\left(\f{1-x_1}{\e}\right)
    \zeta\left(\f{x_2}{\e}\right).
  \end{equation*}
  Clearly, $u_\e\in\mf{D}(\Om)\subset V$.
  By a change of variables, we obtain
  \begin{equation*}
    \int_0^1 x_2^\be|u_\e(1,x_2)|^2\df x_2
    =c_1\e^{\be+1},
  \end{equation*}
  where $c_1=\int_1^2s^\be|\zeta(s)|^2\df s>0$.
  On the other hand, a direct computation yields
  \begin{equation*}
    \int_\Om w|\nabla u_\e|^2\df x
    =c_2\e^\al,
  \end{equation*}
  where $c_2
      =\int_0^1\int_1^2s^\al
      \big(
      |\eta'(r)|^2|\zeta(s)|^2
      +|\eta(r)|^2|\zeta'(s)|^2
      \big)\df s\df r>0$.
  Here, both $c_1$ and $c_2$ are independent of $\e$.

  If \eqref{12.12.3} holds, then
  \begin{equation*}
    c_1\e^{\be+1}\leq Cc_2\e^\al, \text{ for all }\e\in\left(0,\f{1}{2}\right),
  \end{equation*}
  which implies $\e^{\be+1-\al}\leq\f{Cc_2}{c_1}$.
  Letting $\e\to0^+$, we necessarily have
  $\be+1-\al\geq0$, that is, $\be\geq\al-1$.
\end{proof}

\begin{corollary}\label{12.12.C1}
  Let $\al\in(0,1)$. Then there exists a positive
  constant $C$, depending only on $\al$, such that
  \begin{equation*}
    \int_\Ga x_2^{\al-1}|u|^2\df S
    \leq C\int_\Om w|\nabla u|^2\df x,  \mbox{ for all }u\in V.
  \end{equation*}
\end{corollary}

\begin{proof}
Reflection in $x_1=\f{1}{2}$ gives the estimate on the left edge.
For the top edge, the fundamental theorem of calculus and
Cauchy-Schwarz yield, first for $u\in\mf D(\Om)$,
\begin{equation*}
 \int_0^1 |u(x_1,1)|^2\,dx_1
 \leq (1-\al)^{-1}\int_\Om w|\pt_{x_2}u|^2\,dx .
\end{equation*}
The result follows by density and Lemma~\ref{12.12.L1}.
\end{proof}

For any $\be\in\R$, we define the weighted boundary
space
\begin{equation}\label{12.13.2}
  U_\be=L^2(\Ga;x_2^\be),
\end{equation}
where
\begin{equation*}
  L^2(\Ga;x_2^\be)
  =
  \left\{
  g:\Ga\ra\R \text{ measurable}\colon
  \int_\Ga x_2^\be|g|^2\df S<+\iy
  \right\}.
\end{equation*}
The space $U_\be$ is a Hilbert space endowed with
the inner product and the associated norm
\begin{equation*}
  (g,h)_{U_\be}
  =
  \int_\Ga x_2^\be gh\df S,\quad
  \|g\|_{U_\be}
  =
  \left(
  \int_\Ga x_2^\be|g|^2\df S
  \right)^\f{1}{2}.
\end{equation*}

By Lemma~\ref{12.12.L1}, Corollary~\ref{12.12.C1},
and the density of $\mf{D}(\Om)$ in $V$, the trace
operator, initially defined on $\mf{D}(\Om)$, admits
a unique bounded linear extension to $V$, denoted by
\begin{equation}\label{12.12.4}
  \ga_\Ga^\be:V\ra U_\be,  \mbox{ for }\be\geq\al-1.
\end{equation}
Moreover, there exists a positive constant $C$,
depending only on $\al$, such that
\begin{equation}\label{12.12.5}
  \|\ga_\Ga^\be u\|_{U_\be}^2
  \leq C\int_\Om w|\nabla u|^2\df x,  \text{ for all }u\in V
  \mbox{ and all }\be\geq\al-1.
\end{equation}

\begin{remark}\label{12.13.R1}
  The following properties of the weighted boundary
  spaces $U_\be$ will be frequently used in the sequel.

  (i) For any $\be_1,\be_2\in\R$ with
    $\be_1\leq\be_2$, we have the continuous embedding
    \begin{equation*}
      U_{\be_1}\hookrightarrow U_{\be_2},
      \quad
      \|g\|_{U_{\be_2}}\leq\|g\|_{U_{\be_1}}, \text{ for all }g\in U_{\be_1}.
    \end{equation*}

  (ii) For any $\be\in\R$, the dual space of $U_\be$
    can be identified isometrically with $U_{-\be}$
    under the duality pairing
    \begin{equation*}
      \langle h,g\rangle_{U_{-\be},U_\be}
      =\int_\Ga hg\df S, \text{ for all } h\in U_{-\be},  g\in U_\be.
    \end{equation*}

  (iii) For any $\be_1,\be_2\geq\al-1$ with
    $\be_1\leq\be_2$, let
    $i_{\be_1,\be_2}:U_{\be_1}\ra U_{\be_2}$
    denote the canonical embedding.
    By the uniqueness of the continuous extension
    of the trace operator, we have
    \begin{equation*}
      \ga_\Ga^{\be_2}
      =i_{\be_1,\be_2}\circ\ga_\Ga^{\be_1}.
    \end{equation*}
    In particular,
    \begin{equation*}
      \ker\ga_\Ga^{\be_1}
      =\ker\ga_\Ga^{\be_2}.
    \end{equation*}
\end{remark}

\section{Dirichlet map}\label{S3}

Define the quotient space $\mc{X}=V/V_0$, endowed with
the quotient norm
\begin{equation*}
  \|[u]\|_{\mc{X}}
  =\inf_{v\in V_0}\|u+v\|_V.
\end{equation*}
Since $V_0$ is a closed subspace of $V$, $\mc{X}$ is
a Hilbert space. We denote by
\begin{equation*}
  \pi:V\ra\mc{X},\quad \pi u=[u],
\end{equation*}
the canonical quotient map.

\begin{proposition}[Energy lifting]\label{12.12.P1}
  There exists a unique bounded linear map
  \begin{equation*}
    D:\mc{X}\ra V
  \end{equation*}
  such that, for every $h\in\mc{X}$,
  \begin{equation*}
    \pi Dh=h,\quad
    a(Dh,v)=0 \text{ for all }v\in V_0.
  \end{equation*}
  Moreover,
  \begin{equation*}
    \|Dh\|_V=\|h\|_{\mc{X}},
    \quad
    V=V_0\oplus_a D(\mc{X}),
  \end{equation*}
  where $\oplus_a$ denotes the orthogonal direct sum
  with respect to the inner product $a(\cdot,\cdot)$.
\end{proposition}

\begin{proof}
  Since $V_0$ is a closed subspace of the Hilbert
  space $(V,a(\cdot,\cdot))$, we have the orthogonal
  decomposition
  \begin{equation*}
    V=V_0\oplus_a V_0^{\perp_a},
  \end{equation*}
  where $V_0^{\perp_a}
    =
    \left\{
    u\in V\colon a(u,v)=0
    \text{ for all }v\in V_0
    \right\}$.

  For any $h\in\mc{X}$, choose $u\in V$ such that
  $\pi u=h$. By the above orthogonal decomposition,
  there exist unique $u_0\in V_0$ and
  $u_1\in V_0^{\perp_a}$ such that
  \begin{equation*}
    u=u_0+u_1.
  \end{equation*}
  Set $Dh=u_1$. Clearly, $Dh$ is independent of the
  choice of the representative $u$ of $h$, and
  \begin{equation*}
    \pi Dh=h,\quad
    a(Dh,v)=0  \text{ for all }v\in V_0.
  \end{equation*}

  Furthermore, for any $v\in V_0$, we have
  \begin{equation*}
    \begin{split}
      \|u+v\|_V^2
      &=\|Dh+u_0+v\|_V^2=\|Dh\|_V^2+\|u_0+v\|_V^2\geq\|Dh\|_V^2.
    \end{split}
  \end{equation*}
  Taking the infimum over $v\in V_0$ and choosing
  $v=-u_0$, we obtain $\|h\|_{\mc{X}}=\|Dh\|_V$.
  Thus, $D$ is a linear isometry from $\mc{X}$ onto
  $V_0^{\perp_a}$. In particular, $D$ is bounded and
  \begin{equation*}
    V=V_0\oplus_a D(\mc{X}).
  \end{equation*}
  The uniqueness follows from the uniqueness of the
  orthogonal decomposition.
\end{proof}

The trace of an energy function has additional local regularity on
each open edge. This restricts the range of the trace map.

\begin{lemma}\label{12.13.L1}
	For $\be\geq\al-1$, the range of
	$\ga_\Ga^\be:V\to U_\be$ is a dense proper subspace of
	$U_\be$. In particular, there is no bounded linear map
	$B:U_\be\to V$ satisfying $\ga_\Ga^\be Bh=h$ for every
	$h\in\{v|_\Ga:v\in\mf D(\Om)\}$.
\end{lemma}

\begin{proof}
	Every smooth function compactly supported in the relative
	interior of a single edge of $\Ga$ can be extended to an
	element of $\mf D(\Om)$ by means of a cutoff function in
	the normal direction. The linear span of such functions
	is dense in $U_\be$. Indeed, one may first truncate away
	from the endpoints of each edge and then approximate by
	smooth functions, since the boundary weight is bounded
	above and below by positive constants on compact
	subintervals of each edge. Hence, the range of
	$\ga_\Ga^\be$ is dense in $U_\be$.
	
	Set $I=\{1\}\times(\f{1}{3},\f{2}{3})$. 
	Since the coefficient matrix is uniformly positive
	definite on the strip
	$(0,1)\times(\f{1}{3},\f{2}{3})$, the restriction of
	every $v\in V$ to this strip belongs to the usual
	$H^1$ space. By the classical trace theorem, its trace
	on $I$ belongs to $H^\f{1}{2}(I)$ and, by density,
	coincides with the restriction of $\ga_\Ga^\be v$ to $I$.
	
	On the other hand, the indicator function $g=\mathbf{1}_{\{1\}\times(\f{1}{2},\f{3}{5})}$, 
	extended by zero to the remainder of $\Ga$, belongs to
	$U_\be$, but its restriction to $I$ does not belong to
	$H^\f{1}{2}(I)$. Indeed, for any $0<h<\f{1}{10}$,
	the contribution to its squared $H^\f{1}{2}(I)$
	seminorm across the jump is bounded below by
	\[
	\int_0^h\int_0^h(r+s)^{-2}\,dr\,ds=\infty.
	\]
	Consequently, $g$ does not belong to the range of
	$\ga_\Ga^\be$, which is therefore a proper subspace
	of $U_\be$.
	
	Finally, suppose that such a bounded linear map $B$
	exists. By the boundedness of both $\ga_\Ga^\be$ and
	$B$, together with the density of
	$\{v|_\Ga:v\in\mf D(\Om)\}$ in $U_\be$, we obtain
	\[
	\ga_\Ga^\be B=I_{U_\be},
	\]
	which contradicts the fact that $\ga_\Ga^\be$ is not
	surjective. The proof is complete.
\end{proof}

We record a local regularity fact used below. Write
$\Om_\delta=(0,1)\times(\delta,1)$. For each fixed
$0<\delta<1$ and $v\in D(\mcA_0)$,
\begin{equation}\label{12.13.44}
 \|v\|_{H^2(\Om_\delta)}
 \le C_{\al,\delta}\|\mcA_0v\|_{L^2(\Om)} .
\end{equation}
Indeed, let a smooth cutoff $\chi=\chi(x_2)$ vanish below $\f{\de}{2}$ and equal one
above $\delta$. Then $z=\chi v\in H_0^1(\Om_{\f{\de}{2}})$ by the
definition of $V_0$. On that rectangle,
\begin{equation*}
 -\Delta z
 =w^{-1}\bigl(\chi\mcA_0 v-2w\chi'\pt_{x_2}v-(w\chi')'v\bigr)
   +\al x_2^{-1}\pt_{x_2}z .
\end{equation*}
The right-hand side is bounded in $L^2$ by
$C_{\al,\delta}\|\mcA_0v\|_{L^2}$ since
$\|v\|_V^2=(\mcA_0v,v)_{L^2}$. Expanding in the double sine basis
of the rectangle gives the Dirichlet $H^2$ estimate for $z$.
Indeed, the squares of the two frequencies sum to the Laplace
eigenvalue, whose square controls all second derivative multipliers
in the squared norm. This proves \eqref{12.13.44}.

\begin{lemma}\label{12.13.L2}
  Let $\al\in(0,1)$. Then there exists a positive
  constant $C$, depending only on $\al$, such that,
  for any $u\in D(\mcA_0)$,
  \begin{equation}\label{12.13.3}
    \|\pt_{x_1}u\|_{L^2(\Om)}
    \leq C\|\mcA_0u\|_{L^2(\Om)}
  \end{equation}
  and
  \begin{equation}\label{12.13.4}
    \begin{split}
      &\int_0^1x_2^\al
      \left(
      |\pt_{x_1}u(0,x_2)|^2
      +|\pt_{x_1}u(1,x_2)|^2
      \right)\df x_2\leq C\|\mcA_0u\|_{L^2(\Om)}^2.
    \end{split}
  \end{equation}
\end{lemma}

\begin{proof}
  Let $u\in D(\mcA_0)$ and set $f=\mcA_0u$.
  Throughout the proof, $C$ denotes a generic positive
  constant depending only on $\al$, which may vary
  from line to line.

  {\it Step 1}. Proof of \eqref{12.13.3}.

  Set
  \begin{equation*}
    e_n(x_1)=\sqrt{2}\sin(n\pi x_1),
    \quad \mu_n=n\pi,
    \quad n\in\N^*.
  \end{equation*}
  Expanding $u$ and $f$ with respect to the
  orthonormal basis $\{e_n\}_{n\geq1}$ of $L^2(0,1)$,
  we have
  \begin{equation*}
    u(x_1,x_2)=\sum_{n=1}^{+\iy}u_n(x_2)e_n(x_1),
    \quad
    f(x_1,x_2)=\sum_{n=1}^{+\iy}f_n(x_2)e_n(x_1),
  \end{equation*}
  where $u_n(x_2)=\int_0^1u(x_1,x_2)e_n(x_1)\df x_1,
    f_n(x_2)=\int_0^1f(x_1,x_2)e_n(x_1)\df x_1$.
  Let $W_0$ be the closure of $C_c^\iy(0,1)$ for the norm
  \begin{equation*}
     \left(\int_0^1 (|v|^2+s^\al|v'|^2)\,ds\right)^\f{1}{2}.
  \end{equation*}
  Since $s^{-\al}$ is integrable, $W_0$ embeds continuously in
  $W^{1,1}_0(0,1)$, so both endpoint values vanish. Projecting
  $C_c^\iy(\Om)$ approximations of $u$ onto $e_n$ gives $u_n\in W_0$.
  Conversely $e_n\psi\in V_0$ for $\psi\in W_0$, by approximating
  the factors in $H^1_0(0,1)$ and $W_0$, respectively.
  Testing the form equation by $e_n\psi$ and integrating in $x_1$
  shows that $u_n$ satisfies
  \begin{equation*}
    \begin{cases}
      -(x_2^\al u_n')'
      +\mu_n^2x_2^\al u_n=f_n,
      &\mbox{in }(0,1),\\
      u_n(0)=u_n(1)=0,
    \end{cases}
  \end{equation*}
  in the variational sense.

  Set
  \begin{equation*}
    E_n=\int_0^1x_2^\al
    \left(|u_n'|^2+\mu_n^2|u_n|^2\right)\df x_2.
  \end{equation*}
  Taking $u_n$ as a test function, we obtain
  \begin{equation}\label{12.13.5}
    E_n=\int_0^1f_nu_n\df x_2
    \leq\|f_n\|_{L^2(0,1)}
    \|u_n\|_{L^2(0,1)}.
  \end{equation}

  On the other hand, by the weighted Hardy inequality (see Lemma~\ref{11.15.L1}),
  we have
  \begin{equation*}
    \int_0^1x_2^{\al-2}|u_n|^2\df x_2
    \leq \f{4}{(1-\al)^2}\int_0^1x_2^\al|u_n'|^2\df x_2.
  \end{equation*}
  Consequently,
  \begin{equation*}
    \begin{split}
      \int_0^{\mu_n^{-1}}|u_n|^2\df x_2
      &\leq\mu_n^{\al-2}
      \int_0^{\mu_n^{-1}}
      x_2^{\al-2}|u_n|^2\df x_2 \leq C\mu_n^{\al-2}
      \int_0^1x_2^\al|u_n'|^2\df x_2 \leq C\mu_n^{\al-2}E_n.
    \end{split}
  \end{equation*}
  Moreover, $\int_{\mu_n^{-1}}^1|u_n|^2\df x_2
      \leq\mu_n^\al
      \int_{\mu_n^{-1}}^1
      x_2^\al|u_n|^2\df x_2 \leq\mu_n^{\al-2}E_n$.
  Combining the above two inequalities, we obtain
  \begin{equation}\label{12.13.6}
    \mu_n^{2-\al}\|u_n\|_{L^2(0,1)}^2
    \leq CE_n.
  \end{equation}
  It follows from \eqref{12.13.5} and
  \eqref{12.13.6} that
  \begin{equation}\label{12.13.7}
    \mu_n^{2-\al}\|u_n\|_{L^2(0,1)}
    \leq C\|f_n\|_{L^2(0,1)},  \text{ for all }n\in\N^*.
  \end{equation}
  Since $\al\in(0,1)$ and $\mu_n\geq\pi$, we have
  $\mu_n\leq\mu_n^{2-\al}$. Hence,
  \begin{equation*}
    \mu_n^2\|u_n\|_{L^2(0,1)}^2
    \leq C\|f_n\|_{L^2(0,1)}^2.
  \end{equation*}
  The horizontal derivatives of the partial sums are therefore
  Cauchy in $L^2(\Om)$ by orthogonality of the cosines. Their limit
  is $\pt_{x_1}u$ in distributions. Parseval's identity now gives
  \begin{equation*}
    \begin{split}
      \|\pt_{x_1}u\|_{L^2(\Om)}^2
      &=\sum_{n=1}^{+\iy}
      \mu_n^2\|u_n\|_{L^2(0,1)}^2\leq C\sum_{n=1}^{+\iy}
      \|f_n\|_{L^2(0,1)}^2=C\|f\|_{L^2(\Om)}^2.
    \end{split}
  \end{equation*}
  This proves \eqref{12.13.3}.

  {\it Step 2}. Proof of \eqref{12.13.4}.

  For each $N\in\N^*$, set
  \begin{equation*}
    u^N(x_1,x_2)=\sum_{n=1}^Nu_n(x_2)e_n(x_1),
    \quad
    f^N(x_1,x_2)=\sum_{n=1}^Nf_n(x_2)e_n(x_1).
  \end{equation*}
  The modal equations imply $u^N\in V_0$ and
  $\mcA u^N=f^N$ in distributions, hence $u^N\in D(\mcA_0)$.
  Since $\|u^N-u\|_V\leq C\|f^N-f\|_{L^2(\Om)}$, we obtain
  \begin{equation*}
    u^N\ra u \mbox{ in }V_0,\quad
    f^N\ra f \mbox{ in }L^2(\Om)
  \end{equation*}
  as $N\ra+\iy$.

  Set $m(x_1)=2x_1-1$. For each fixed
  $x_1\in(0,1)$, the function
  $m(x_1)\pt_{x_1}u^N(x_1,\cdot)$ belongs to
  $W_0$.
  Thus, using the one-dimensional variational
  equations satisfied by $u_n$, we obtain
  \begin{equation*}
    \begin{split}
      &\int_\Om f^Nm\pt_{x_1}u^N\df x =-\int_\Om x_2^\al
      \pt_{x_1x_1}u^N
      m\pt_{x_1}u^N\df x +\int_\Om x_2^\al
      \pt_{x_2}u^N
      m\pt_{x_1x_2}u^N\df x \equiv I_1+I_2.
    \end{split}
  \end{equation*}

  Integrating by parts with respect to $x_1$ and
  noting that $m(0)=-1$, $m(1)=1$, and $m'=2$,
  we obtain
  \begin{equation*}
    \begin{split}
      I_1
      &=-\f12\int_\Om x_2^\al m
      \pt_{x_1}|\pt_{x_1}u^N|^2\df x=-\f12\int_0^1x_2^\al
      \left[
      m|\pt_{x_1}u^N|^2
      \right]_{x_1=0}^{x_1=1}\df x_2 +\f12\int_\Om x_2^\al m'
      |\pt_{x_1}u^N|^2\df x\\
      &=-\f12\int_0^1x_2^\al
      \left(
      |\pt_{x_1}u^N(0,x_2)|^2
      +|\pt_{x_1}u^N(1,x_2)|^2
      \right)\df x_2 +\int_\Om x_2^\al
      |\pt_{x_1}u^N|^2\df x.
    \end{split}
  \end{equation*}
  Similarly, since
  $\pt_{x_2}u^N(0,x_2)
  =\pt_{x_2}u^N(1,x_2)=0$
  for a.e. $x_2\in(0,1)$, we have
  \begin{equation*}
    \begin{split}
      I_2
      &=\f12\int_\Om x_2^\al m
      \pt_{x_1}|\pt_{x_2}u^N|^2\df x\\
      &=\f12\int_0^1x_2^\al
      \left[
      m|\pt_{x_2}u^N|^2
      \right]_{x_1=0}^{x_1=1}\df x_2 -\f12\int_\Om x_2^\al m'
      |\pt_{x_2}u^N|^2\df x =-\int_\Om x_2^\al
      |\pt_{x_2}u^N|^2\df x.
    \end{split}
  \end{equation*}
  Consequently,
  \begin{equation}\label{12.13.8}
    \begin{split}
      &\f12\int_0^1x_2^\al
      \left(
      |\pt_{x_1}u^N(0,x_2)|^2
      +|\pt_{x_1}u^N(1,x_2)|^2
      \right)\df x_2\\
      &=\int_\Om x_2^\al
      \left(
      |\pt_{x_1}u^N|^2
      -|\pt_{x_2}u^N|^2
      \right)\df x -\int_\Om f^Nm\pt_{x_1}u^N\df x\\
      &\leq\int_\Om w|\nabla u^N|^2\df x
      +\|f^N\|_{L^2(\Om)}
      \|\pt_{x_1}u^N\|_{L^2(\Om)}.
    \end{split}
  \end{equation}

  On the other hand, by the weighted Poincar\'e
  inequality, we have
  \begin{equation*}
    \begin{split}
      \int_\Om w|\nabla u^N|^2\df x
      &=(f^N,u^N)_{L^2(\Om)} \leq\|f^N\|_{L^2(\Om)}
      \|u^N\|_{L^2(\Om)} \leq C\|f^N\|_{L^2(\Om)}
      \left(
      \int_\Om w|\nabla u^N|^2\df x
      \right)^\f12.
    \end{split}
  \end{equation*}
  Hence, $\int_\Om w|\nabla u^N|^2\df x
    \leq C\|f^N\|_{L^2(\Om)}^2$.
  Combining this inequality with \eqref{12.13.3}
  and \eqref{12.13.8}, we obtain
  \begin{equation}\label{12.13.9}
    \begin{split}
      &\int_0^1x_2^\al
      \left(
      |\pt_{x_1}u^N(0,x_2)|^2
      +|\pt_{x_1}u^N(1,x_2)|^2
      \right)\df x_2 \leq C\|f^N\|_{L^2(\Om)}^2
      \leq C\|f\|_{L^2(\Om)}^2,
    \end{split}
  \end{equation}
  where $C$ is independent of $N$.

  Furthermore, applying \eqref{12.13.9} to
  $u^N-u^M$, we obtain
  \begin{equation*}
    \begin{split}
      &\sum_{j=0}^1\int_0^1x_2^\al
      |\pt_{x_1}(u^N-u^M)(j,x_2)|^2\df x_2 \leq C\|f^N-f^M\|_{L^2(\Om)}^2
      \ra0
    \end{split}
  \end{equation*}
  as $N,M\ra+\iy$.
  Therefore, for each $j=0,1$, there exists
  $g_j\in L^2((0,1);x_2^\al)$ such that
  \begin{equation*}
    \pt_{x_1}u^N(j,\cdot)\ra g_j \mbox{ in }L^2((0,1);x_2^\al)
  \end{equation*}
  as $N\ra+\iy$.

  By \eqref{12.13.44} applied to $u^N-u$, we have convergence in
  $H^2(\Om_\delta)$ for every fixed $\delta>0$ less than one.
  The ordinary trace theorem therefore shows that
  $g_j$ coincides with the local Sobolev trace of
  $\pt_{x_1}u$ on $\Ga_1^j$. Thus, we denote
  \begin{equation*}
    g_j=\pt_{x_1}u(j,\cdot),\mbox{ for } j=0,1.
  \end{equation*}
  Passing to the limit in \eqref{12.13.9}, we obtain
  \begin{equation*}
    \begin{split}
      &\int_0^1x_2^\al
      \left(
      |\pt_{x_1}u(0,x_2)|^2
      +|\pt_{x_1}u(1,x_2)|^2
      \right)\df x_2 \leq C\|f\|_{L^2(\Om)}^2
      =C\|\mcA_0u\|_{L^2(\Om)}^2.
    \end{split}
  \end{equation*}
  This proves \eqref{12.13.4}.
\end{proof}

The following lemma establishes a weighted $L^2$-lifting
associated with the operator $\mcA_0$.

\begin{lemma}\label{12.13.L3}
  Let $\al-1\leq\be\leq\al$. Then there exists a
  unique bounded linear operator
  \begin{equation*}
    D_\be:U_\be\ra L^2(\Om)
  \end{equation*}
  such that, for any $h\in U_\be$,
  \begin{equation}\label{12.13.10}
    (D_\be h,\mcA_0 v)_{L^2(\Om)}
    =-\int_\Ga h w\f{\pt v}{\pt\nu}\df S,  \text{ for all }v\in D(\mcA_0).
  \end{equation}
  Moreover, there exists a positive constant $C$,
  depending only on $\al$, such that
  \begin{equation}\label{12.13.11}
    \|D_\be h\|_{L^2(\Om)}
    \leq C\|h\|_{U_\be},  \text{ for all }h\in U_\be.
  \end{equation}
  In addition, the operator $D_\be$ is consistent
  with the Dirichlet map $D$ constructed in
  Proposition~\ref{12.12.P1}, in the sense that
  \begin{equation}\label{12.13.12}
    D_\be(\ga_\Ga^\be u)=D([u]),  \text{ for all }u\in V.
  \end{equation}
\end{lemma}

\begin{proof}
  Throughout the proof, $C$ denotes a generic
  positive constant depending only on $\al$.

  {\it Step 1}. A boundary regularity estimate.

  Let $v\in D(\mcA_0)$. By \eqref{12.13.4} and $|\f{\pt v}{\pt \nu}|=|\pt_{x_1}v|$ on $\Ga_1^0\cup \Ga_1^1$,
  we have
  \begin{equation*}
    \int_{\Ga_1^0\cup\Ga_1^1}
    x_2^\al\left|\f{\pt v}{\pt\nu}\right|^2\df S
    \leq C\|\mcA_0v\|_{L^2(\Om)}^2.
  \end{equation*}

  For the upper edge, \eqref{12.13.44} with $\delta=1/2$ and
  the trace theorem give
  \begin{equation*}
    \int_{\Ga_2^1}|\f{\pt v}{\pt\nu}|^2\,dS
    \leq C\|v\|_{H^2(\Om_{1/2})}^2
    \leq C\|\mcA_0v\|_{L^2(\Om)}^2 .
  \end{equation*}
  Consequently,
  \begin{equation}\label{12.13.13}
    \int_\Ga x_2^\al\left|\f{\pt v}{\pt \nu}\right|^2\df S
    \leq C\|\mcA_0v\|_{L^2(\Om)}^2.
  \end{equation}

  Since $\be\leq\al$, we have
  $2\al-\be\geq\al$. Hence,
  \begin{equation}\label{12.13.14}
    \begin{split}
      \left\|w\f{\pt v}{\pt \nu}\right\|_{U_{-\be}}^2
      &=\int_\Ga x_2^{-\be}
      \left|w\f{\pt v}{\pt \nu}\right|^2\df S =\int_\Ga x_2^{2\al-\be}
      \left|\f{\pt v}{\pt \nu}\right|^2\df S \\
      &\leq\int_\Ga x_2^\al
      \left|\f{\pt v}{\pt \nu}\right|^2\df S \leq C\|\mcA_0v\|_{L^2(\Om)}^2.
    \end{split}
  \end{equation}

  {\it Step 2}. Construction of $D_\be$.

  For any $h\in U_\be$, define the linear
  functional $\ell_h$ on $L^2(\Om)$ by
  \begin{equation*}
    \ell_h(f)
    =-\int_\Ga h w
    \f{\pt (\mcA_0^{-1}f)}{\pt \nu}\df S,  \text{ for all }f\in L^2(\Om).
  \end{equation*}
  By the Cauchy-Schwarz inequality and
  \eqref{12.13.14}, we have
  \begin{equation*}
    \begin{split}
      |\ell_h(f)|
      &\leq\|h\|_{U_\be}
      \left\|w\f{\pt (\mcA_0^{-1}f)}{\pt\nu}\right\|_{U_{-\be}} \leq C\|h\|_{U_\be}
      \|f\|_{L^2(\Om)}.
    \end{split}
  \end{equation*}
  Thus, $\ell_h$ is a bounded linear functional
  on $L^2(\Om)$.

  By the Riesz representation theorem, there exists
  a unique element $D_\be h\in L^2(\Om)$ such that
  \begin{equation*}
    (D_\be h,f)_{L^2(\Om)}=\ell_h(f),  \text{ for all }f\in L^2(\Om).
  \end{equation*}
  Moreover,
  \begin{equation*}
    \|D_\be h\|_{L^2(\Om)}
    =\|\ell_h\|_{(L^2(\Om))'}
    \leq C\|h\|_{U_\be}.
  \end{equation*}
  Taking $f=\mcA_0v$ for any $v\in D(\mcA_0)$,
  we obtain
  \begin{equation*}
    (D_\be h,\mcA_0v)_{L^2(\Om)}
    =-\int_\Ga h w\f{\pt v}{\pt\nu}\df S.
  \end{equation*}
  Hence, \eqref{12.13.10} and \eqref{12.13.11}
  follow. The linearity of $D_\be$ follows from
  the linearity of the map $h\mapsto\ell_h$.

  {\it Step 3}. Consistency with the Dirichlet map.

  Let $u\in V$ and set $z=D([u])$. By Proposition
  \ref{12.12.P1}, we have
  \begin{equation*}
    z-u\in V_0,\quad
    a(z,v)=0 \text{ for all }v\in V_0.
  \end{equation*}
  In particular,
  \begin{equation*}
    \ga_\Ga^\be z=\ga_\Ga^\be u.
  \end{equation*}

  For any $v\in D(\mcA_0)$, the generalized Green's
  formula (see Remark~\ref{12.13.R2} below)  yields
  \begin{equation*}
    \begin{split}
      (z,\mcA_0v)_{L^2(\Om)}
      &=a(z,v)
      -\int_\Ga
      (\ga_\Ga^\be z)w\f{\pt v}{\pt\nu}\df S =-\int_\Ga
      (\ga_\Ga^\be u)w\f{\pt v}{\pt\nu}\df S =(D_\be(\ga_\Ga^\be u),
      \mcA_0v)_{L^2(\Om)}.
    \end{split}
  \end{equation*}
  Since $\mcA_0:D(\mcA_0)\ra L^2(\Om)$ is
  bijective, we conclude that
  \begin{equation*}
    D_\be(\ga_\Ga^\be u)=z=D([u]).
  \end{equation*}
  This proves \eqref{12.13.12}.
\end{proof}

\begin{remark}\label{12.13.R2}
For $\al-1\leq\be\leq\al$, we justify the Green's identity
\begin{equation}\label{12.13.15}
  (z,\mcA_0v)_{L^2(\Om)}
  =
  a(z,v)
  -\int_\Ga
  (\ga_\Ga^\be z)w\f{\pt v}{\pt\nu}\df S,
\end{equation}
for all $z\in V$ and $v\in D(\mcA_0)$.

Indeed, for any $z\in\mf{D}(\Om)$, since $z$
vanishes in a neighborhood of the degenerate boundary
$\Ga_2^0$, \eqref{12.13.15} follows from the
classical Green's formula on a truncated rectangle, using \eqref{12.13.44}
and choosing the artificial lower edge below the support of $z$.

By the density of $\mf{D}(\Om)$ in $V$, the
continuity of the trace operator
$\ga_\Ga^\be:V\ra U_\be$, and the boundary regularity
estimate
\begin{equation*}
  \left\|w\f{\pt v}{\pt\nu}\right\|_{U_{-\be}}
  \leq C\|\mcA_0v\|_{L^2(\Om)},
\end{equation*}
we conclude that \eqref{12.13.15} holds for all
$z\in V$ and $v\in D(\mcA_0)$.

We can now identify the kernel of the trace. Clearly $V_0$ is
contained in it. If $\ga_\Ga^\be u=0$, then \eqref{12.13.12}
gives $D([u])=0$ and hence $[u]=0$. Thus
$\ker\ga_\Ga^\be=V_0$ in this range and, by
Remark~\ref{12.13.R1}(iii), for every $\be\geq\al-1$.
In particular, $V/V_0$ is naturally identified with the trace
range equipped with the quotient norm.
\end{remark}

\begin{corollary}\label{12.13.C1}
  Let $\al-1\leq\be\leq\al$, and let
  \begin{equation*}
    D_\be^*:L^2(\Om)\ra U_\be
  \end{equation*}
  denote the Hilbert adjoint of the Dirichlet map
  $D_\be$ constructed in Lemma~\ref{12.13.L3}.
  Then
  \begin{equation*}
    D_\be^*\mcA_0v
    =-x_2^{\al-\be}\f{\pt v}{\pt\nu},  \text{ for all }v\in D(\mcA_0).
  \end{equation*}
  Moreover, there exists a positive constant $C$,
  depending only on $\al$, such that
  \begin{equation*}
    \|D_\be^*\mcA_0v\|_{U_\be}
    \leq C\|\mcA_0v\|_{L^2(\Om)},  \text{ for all }v\in D(\mcA_0).
  \end{equation*}
\end{corollary}

\begin{proof}
  For any $v\in D(\mcA_0)$ and $h\in U_\be$,
  by Lemma~\ref{12.13.L3}, we have
  \begin{equation*}
    \begin{split}
      (D_\be^*\mcA_0v,h)_{U_\be}
      &=(\mcA_0v,D_\be h)_{L^2(\Om)} =-\int_\Ga x_2^\al h
      \f{\pt v}{\pt\nu}\df S =-\int_\Ga x_2^\be h
      x_2^{\al-\be}\f{\pt v}{\pt\nu}\df S.
    \end{split}
  \end{equation*}
  Hence,
  \begin{equation*}
    D_\be^*\mcA_0v
    =-x_2^{\al-\be}\f{\pt v}{\pt\nu}.
  \end{equation*}
  The desired estimate follows from the boundedness
  of $D_\be^*$.
\end{proof}

\section{Abstract formulation of the boundary control system}\label{S4}

Let $H=L^2(\Omega)$ and $\alpha-1\leq\beta\leq\alpha$.

\subsection{State spaces and the extrapolation space}\label{S4.1}

From Remark~\ref{12.13.R3}, for $s\geq0$, set $H_s=D(\mathcal A_0^\f{s}{2})$, endowed with the norm
$\|v\|_{H_s}=\|\mathcal A_0^\f{s}{2}v\|_H$. For $s>0$, let
$H_{-s}=H_s'$ with respect to the pivot space $H$.
In particular,
\begin{equation*}
  H_2=D(\mathcal A_0),\quad H_1=V_0,\quad H_0=H,
  \quad H_{-1}=V_0',\quad H_{-2}=[D(\mathcal A_0)]'.
\end{equation*}
The norms on these dual spaces are those induced by the Hilbert scale.
Writing $\{(\lambda_n^0,\Phi_n^0)\}_{n\geq1}$ for the eigenpairs of
$\mathcal A_0$, we have, for $s>0$,
\begin{equation*}
  \|g\|_{H_{-s}}^2=\sum_{n=1}^\infty(\lambda_n^0)^{-s}
  |\langle g,\Phi_n^0\rangle_{H_{-s},H_s}|^2.
\end{equation*}
Consequently, $\mathcal A_0^{-\f{s}{2}}$ admits an isometric extension
from $H_{-s}$ onto $H$. More generally, the spectral powers are
understood as isometric isomorphisms
$\mathcal A_0^r:H_s\to H_{s-2r}$ for $r,s\in\mathbb R$,
whenever an extension is needed.

For $s\in\mathbb R$, define
\begin{equation*}
  \mathcal H_s=H_s\times H_{s-1},\quad
  \|(y,z)\|_{\mathcal H_s}^2=\|y\|_{H_s}^2+\|z\|_{H_{s-1}}^2.
\end{equation*}
In particular,
\begin{equation*}
  \mathcal H_1=V_0\times H,\quad
  \mathcal H_0=H\times H_{-1},\quad
  \mathcal H_{-1}=H_{-1}\times H_{-2}.
\end{equation*}
We denote by $\widetilde{\mathcal A}_0:H\to H_{-2}$ the extension
of $\mathcal A_0$ defined by
\begin{equation}\label{12.13.16}
  \langle\widetilde{\mathcal A}_0y,v\rangle_{H_{-2},H_2}
  =(y,\mathcal A_0v)_H,\text{ for all } y\in H,  v\in H_2.
\end{equation}
Since $\mathcal A_0:H_2\to H$ is an isometric isomorphism,
its dual extension is also an isometric isomorphism. In particular,
\begin{equation*}
  \|\widetilde{\mathcal A}_0y\|_{H_{-2}}=\|y\|_H.
\end{equation*}
Its restriction to $H_1$ takes values in $H_{-1}$ and satisfies
\begin{equation*}
  \langle\widetilde{\mathcal A}_0y,v\rangle_{H_{-1},H_1}
  =a(y,v),\text{ for all } y,v\in H_1.
\end{equation*}

\subsection{The wave operator}\label{S4.2}

Define the operator $\mathfrak A$ on $\mathcal H_0$ by
\begin{equation*}
  \mathfrak A(y,z)=(z,-\widetilde{\mathcal A}_0y),\quad
  D(\mathfrak A)=H_1\times H.
\end{equation*}
The map
\begin{equation*}
  J:\mathcal H_0\to H\times H,\quad
  J(y,z)=(y,\mathcal A_0^{-\f{1}{2}}z)
\end{equation*}
is an isometric isomorphism. Its inverse is given by
$J^{-1}(p,q)=(p,\mathcal A_0^\f{1}{2}q)$, where the second component
is understood in $H_{-1}$. A direct computation gives
\begin{equation*}
  J\mathfrak A J^{-1}=
  \begin{pmatrix}0&\mathcal A_0^\f{1}{2}\\-\mathcal A_0^\f{1}{2}&0\end{pmatrix},
  \quad D(J\mathfrak A J^{-1})=H_1\times H_1.
\end{equation*}
Since $\mathcal A_0^\f{1}{2}$ is self-adjoint, this block operator is
skew-adjoint (as follows directly by computing its adjoint on the
product space). Thus $\mathfrak A$ is skew-adjoint on $\mathcal H_0$.
By Stone's theorem applied to the complexification, it generates a
strongly continuous orthogonal group $S(t)$, $t\in\mathbb R$, on the
real space. On each eigenmode associated with the eigenvalue $\lambda$,
the group $S(t)$ acts via the matrix
\begin{equation*}
	\begin{pmatrix}
		\cos(\sqrt{\lambda}t)
		&\lambda^{-\f{1}{2}}\sin(\sqrt{\lambda}t)\\
		-\lambda^{\f{1}{2}}\sin(\sqrt{\lambda}t)
		&\cos(\sqrt{\lambda}t)
	\end{pmatrix}.
\end{equation*}
This matrix preserves $\lambda^s|y|^2+\lambda^{s-1}|z|^2$.
Consequently the group acts isometrically on every $\mcH_s$. We
denote the resulting strongly continuous groups by $S_s(t)$, with
$S_0(t)=S(t)$.

Since $\mathcal A_0$ is strictly positive, $0\in\rho(\mathfrak A)$ and
\begin{equation*}
  \mathfrak A^{-1}(y,z)=(-\mathcal A_0^{-1}z,y),
  \text{ for all } (y,z)\in\mathcal H_0.
\end{equation*}
Here $\mathcal A_0^{-1}:H_{-1}\to H_1$ denotes the spectral extension.
Consequently,
\begin{equation*}
  \begin{split}
    \|\mathfrak A^{-1}(y,z)\|_{\mathcal H_0}^2
    &=\|\mathcal A_0^{-1}z\|_H^2+\|y\|_{H_{-1}}^2 =\|z\|_{H_{-2}}^2+\|y\|_{H_{-1}}^2
    =\|(y,z)\|_{\mathcal H_{-1}}^2.
  \end{split}
\end{equation*}
Since $\mathcal H_0$ is dense in $\mathcal H_{-1}$, the latter is
precisely the extrapolation space obtained by completing
$\mathcal H_0$ in the norm $\|\mathfrak A^{-1}\cdot\|_{\mathcal H_0}$.
The commutation of $S(t)$ with $\mathfrak A^{-1}$ shows that $S(t)$
is isometric for this norm. Hence it extends uniquely to a strongly
continuous orthogonal group $S_{-1}(t)$ on $\mathcal H_{-1}$.
Its generator $\mathfrak A_{-1}$ has domain $\mathcal H_0$ and satisfies
\begin{equation*}
  \mathfrak A_{-1}(y,z)=(z,-\widetilde{\mathcal A}_0y),
  \text{ for all } (y,z)\in\mathcal H_0.
\end{equation*}
Indeed, the displayed operator is the continuous extension of
$\mathfrak A$ from $\mathcal H_0$ onto $\mathcal H_{-1}$, and the
extended inverse identifies the generator domain with $\mathcal H_0$.

\subsection{The boundary control operator}\label{S4.3}

Define
\begin{equation}\label{12.13.17}
  \mathfrak B_\beta h=\begin{pmatrix}0\\\widetilde{\mathcal A}_0D_\beta h\end{pmatrix},
  \text{ for all } h\in U_\beta.
\end{equation}
By Lemma~\ref{12.13.L3},
$\mathfrak B_\beta\in\mathcal L(U_\beta,\mathcal H_{-1})$. Indeed,
\begin{equation*}
  \|\mathfrak B_\beta h\|_{\mathcal H_{-1}}
  =\|\widetilde{\mathcal A}_0D_\beta h\|_{H_{-2}}
  =\|D_\beta h\|_H\leq C_\alpha\|h\|_{U_\beta}.
\end{equation*}
By \eqref{12.13.16} and \eqref{12.13.10},
\begin{equation}\label{12.13.20}
  \langle\widetilde{\mathcal A}_0D_\beta h,v\rangle_{H_{-2},H_2}
  =-\int_\Gamma hw\frac{\partial v}{\partial\nu}\,dS,
  \text{ for all } h\in U_\beta, v\in H_2.
\end{equation}
Taking $v\in C_c^\infty(\Omega)$ in this identity gives
$(D_\beta h,\mathcal A v)_H=0$. Since $\mathcal A$ is formally
self-adjoint, it follows that
\begin{equation*}
  -\operatorname{div}(w\nabla D_\beta h)=0
  \text{ in }\mathcal D'(\Omega).
\end{equation*}
Thus $D_\beta h$ is $w$-harmonic in the distributional sense.
Nevertheless, $\widetilde{\mathcal A}_0D_\beta h$ need not vanish in
$H_{-2}$. Identity \eqref{12.13.20} describes its action on boundary tests.

To justify the abstract formulation, let $y\in V$ satisfy
$\gamma_\Gamma^\beta y=u$. By the generalized Green's formula \eqref{12.13.15} and
\eqref{12.13.10}, for every $v\in H_2$,
\begin{equation*}
  \begin{split}
    \langle\widetilde{\mathcal A}_0(y-D_\beta u),v\rangle_{H_{-2},H_2}
    &=(y-D_\beta u,\mathcal A_0v)_H =(y,\mathcal A_0v)_H+\int_\Gamma uw\frac{\partial v}{\partial\nu}\,dS =a(y,v).
  \end{split}
\end{equation*}
Moreover, the consistency of the two Dirichlet maps gives
$y-D_\beta u=y-D([y])\in V_0$. Thus the variational equation
$y_{tt}+a(y,\cdot)=f$ on $V_0$ yields the abstract second-order equation
\begin{equation*}
  y_{tt}+\widetilde{\mathcal A}_0y
  =\widetilde{\mathcal A}_0D_\beta u+f \text{ in }H_{-2}.
\end{equation*}
Accordingly, the boundary control problem \eqref{12.12.1} is
represented by
\begin{equation}\label{12.13.21}
  \begin{cases}
    Y_t=\mathfrak A_{-1}Y+\mathfrak B_\beta u+F,\\
    Y(0)=Y^0,
  \end{cases}
  \mbox{ for } Y=\begin{pmatrix}y\\y_t\end{pmatrix},
  F=\begin{pmatrix}0\\f\end{pmatrix},
  Y^0=\begin{pmatrix}y^0\\y^1\end{pmatrix}.
\end{equation}
For general controls, this is understood as a mild evolution equation
on the extrapolation space. No classical boundary trace of $y$ is
asserted. In particular, before admissibility is established, the
term $\mathfrak A_{-1}Y$ need not be defined pointwise. The evolution
identity may instead be interpreted distributionally in time in the
next extrapolation space $\mathcal H_{-2}=H_{-2}\times H_{-3}$,
using the continuous spectral extension of the wave operator.

\subsection{Mild solutions and admissibility}\label{S4.4}

For $Y^0\in\mathcal H_0$, $f\in L^2(0,T;H)$ and
$u\in L^2(0,T;U_\beta)$, the unique extrapolation-space mild solution is
\begin{equation}\label{12.13.18}
  Y(t)=S(t)Y^0+\int_0^t S(t-r)F(r)\,dr
  +\int_0^t S_{-1}(t-r)\mathfrak B_\beta u(r)\,dr.
\end{equation}
All terms are understood in $\mathcal H_{-1}$ via the natural
embedding of $\mathcal H_0$. Existence, uniqueness and continuity
follow from the variation-of-constants theorem for $S_{-1}(t)$,
since the forcing belongs to $L^1(0,T;\mathcal H_{-1})$.
The isometry of $S_{-1}(t)$ and the Cauchy--Schwarz inequality yield
\begin{equation*}
  \left\|\int_0^t S_{-1}(t-r)\mathfrak B_\beta u(r)\,dr\right\|_{\mathcal H_{-1}}
  \leq C\sqrt t\,\|u\|_{L^2(0,t;U_\beta)},
\end{equation*}
where the positive constant $C$ depends only on $\al$.
Consequently,
\begin{equation*}
  \|Y\|_{C([0,T];\mathcal H_{-1})}
  \leq C\bigl(\|Y^0\|_{\mathcal H_0}
  +\|f\|_{L^2(0,T;H)}+\|u\|_{L^2(0,T;U_\beta)}\bigr),
\end{equation*}
where the positive constant $C$ depends only on $\al$ and $T$.
The boundedness of the Dirichlet map alone does not imply that the
last integral in \eqref{12.13.18} belongs to $\mathcal H_0$.
To obtain well-posedness in $\mathcal H_0$, it remains to establish
$L^2$-admissibility of $\mathfrak B_\beta$, namely
\begin{equation}\label{12.13.19}
  \left\|\int_0^T S_{-1}(T-r)\mathfrak B_\beta u(r)\,dr\right\|_{\mathcal H_0}
  \leq C\|u\|_{L^2(0,T;U_\beta)},
  \text{ for all } u\in L^2(0,T;U_\beta),
\end{equation}
where $C$ depends only on $\al, \be$ and $T$.
The integral is initially defined in $\mathcal H_{-1}$, and the
estimate includes the assertion that it belongs to $\mathcal H_0$.
By time translation and zero extension of controls, the same bound
holds at all $t\in[0,T]$. Continuity in $\mathcal H_0$ then follows
from the group property and the vanishing $L^2$ norm of the control
on shrinking time intervals.
We next prove admissibility at $\beta=\beta_*$ by a hidden
regularity estimate for the adjoint wave equation.

\section{Hidden regularity and admissibility of the boundary control operator}\label{S5}

Throughout this section, let $\beta_* = \alpha-1$.

\subsection{Hidden regularity of the adjoint equation}\label{S5.1}

Consider the homogeneous adjoint equation
\begin{equation}\label{12.13.22}
  \begin{cases}
    \phi_{tt}+\mathcal A_0\phi=0, &\text{in }Q,\\
    \phi=0,&\text{on }\partial\Omega\times(0,T),\\
    \phi(0)=\phi^0,  \phi_t(0)=\phi^1,&\text{in }\Omega.
  \end{cases}
\end{equation}
For $(\phi^0,\phi^1)\in\mathcal H_1$, the spectral theorem yields a unique energy solution in $C([0,T];V_0)\cap C^1([0,T];H)$, with conserved energy
\begin{equation*}
  E_\phi(t)=\frac12\left(\|\phi_t(t)\|_H^2+a(\phi(t),\phi(t))\right)=E_\phi(0).
\end{equation*}

\begin{theorem}\label{12.13.T1}
  Let $T>0$. There exists a constant $C>0$, depending only on $\alpha$, such that every energy solution of \eqref{12.13.22} satisfies
  \begin{equation}\label{12.13.23}
    \int_0^T\int_\Gamma x_2^{\alpha+1}\left|\f{\pt\phi}{\pt\nu}\right|^2\,dS\,dt
    \leq C(1+T)E_\phi(0).
  \end{equation}
  The normal derivative is understood as the continuous extension of the normal derivative of finite spectral sums.
\end{theorem}

\begin{proof}
  We first assume that the initial data are finite linear combinations of eigenfunctions of $\mathcal A_0$. Thus $\phi$ and all its time derivatives take values in $D(\mathcal A_0)$. On every closed strip separated from $x_2=0$, the solution has $H^2$ regularity up to the boundary, by \eqref{12.13.44}.

  Choose a smooth function $\rho:[0,\infty)\to[0,1]$ with $\rho=0$ on $[0,1]$ and $\rho=1$ on $[2,\infty)$. For $0<\e<\f{1}{4}$, set
  \begin{equation*}
    b_\e(s)=s\rho(\e^{-1}s),\quad
    q_\e(x)=\big(b_\e(x_2)(2x_1-1),0\big).
  \end{equation*}
  Then $0\leq b_\e(s)\leq s$ and $\|b_\e'\|_{L^\infty(0,1)}\leq C$ uniformly in $\e$. Moreover, $q_\e\cdot\nabla w=0$.

  For a smooth vector field $q$ vanishing near the degenerate boundary, multiplication of the adjoint equation by $q\cdot\nabla\phi$ and integration by parts give the Rellich identity
  \begin{equation}\label{12.13.24}
    \begin{split}
      \frac12\int_0^T\int_\Gamma w\left|\f{\pt\phi}{\pt\nu}\right|^2(q\cdot\nu)\,dS\,dt
      &=\left[\int_\Omega \phi_t (q\cdot\nabla\phi)\,dx\right]_0^T +\int_Q w\sum_{i,j=1}^2\partial_i q_j\,\partial_i\phi\,\partial_j\phi\,dx\,dt \\
      &\hspace{4.5mm} +\frac12\int_Q (\operatorname{div}q)|\phi_t|^2\,dx\,dt-\frac12\int_Q[\operatorname{div}(wq)]|\nabla\phi|^2\,dx\,dt.
    \end{split}
  \end{equation}
  Indeed, the time integration uses the zero boundary trace of $\phi_t$, and the spatial integration uses $\nabla\phi=\f{\pt \phi}{\pt\nu}\nu$ on the nondegenerate edges. All integrations can be performed on a rectangle truncated below the support of $q$, so no boundary term at the artificial lower edge occurs.

  For $q=q_\e$, we have $q\cdot\nu=b_\e(x_2)$ on the two vertical edges and zero on the upper edge. Furthermore,
  \begin{equation*}
    |q_\e|^2\leq x_2^2\leq w,\quad
    |\nabla q_\e|+|\operatorname{div}q_\e|\leq C,
    \quad |\operatorname{div}(wq_\e)|\leq Cw.
  \end{equation*}
  By Cauchy-Schwarz and conservation of energy, the absolute value of the right-hand side of \eqref{12.13.24} is bounded by $C(1+T)E_\phi(0)$ uniformly in $\e$. Consequently,
  \begin{equation*}
    \sum_{j=0}^1\int_0^T\int_0^1 x_2^\alpha b_\e(x_2)|\partial_{x_1}\phi(j,x_2,t)|^2\,dx_2\,dt
    \leq C(1+T)E_\phi(0).
  \end{equation*}
  Since
  \begin{equation*}
    0\leq b_\e(x_2)\leq x_2,\quad
    b_\e(x_2)\ra x_2 \mbox{ as }\e\ra0^+,
  \end{equation*}
  for all $x_2\in(0,1)$, it follows from Fatou's lemma
  that
  \begin{equation*}
    \begin{split}
      &\sum_{j=0}^1\int_0^T\int_0^1
      x_2^{\al+1}
      |\pt_{x_1}\phi(j,x_2,t)|^2\df x_2\df t\\
      &\leq\liminf_{\e\ra0^+}
      \sum_{j=0}^1\int_0^T\int_0^1
      x_2^\al b_\e(x_2)
      |\pt_{x_1}\phi(j,x_2,t)|^2\df x_2\df t \leq C(1+T)E_\phi(0).
    \end{split}
  \end{equation*}
  Consequently,
  \begin{equation}\label{12.13.25}
    \int_0^T\int_{\Ga_1^0\cup\Ga_1^1}
    x_2^{\al+1}
    \left|\f{\pt\phi}{\pt\nu}\right|^2
    \df S\df t
    \leq C(1+T)E_\phi(0).
  \end{equation}

  For the upper edge choose $q=(0,\chi(x_2))$, where $\chi$ is smooth, vanishes on $[0,\f{1}{3}]$, and equals one on $[\f{2}{3},1]$. Then $q\cdot\nu=1$ on the upper edge and zero on the vertical edges. Since $w$ is bounded away from zero on the support of $q$, we again have $|q|^2\leq Cw$, $|\nabla q|\leq C$, and $|\operatorname{div}(wq)|\leq Cw$. Applying \eqref{12.13.24} gives
  \begin{equation}\label{12.13.26}
    \int_0^T\int_{\Gamma_2^1}\left|\f{\pt\phi}{\pt\nu}\right|^2\,dS\,dt\leq C(1+T)E_\phi(0).
  \end{equation}
  Combining \eqref{12.13.25} and \eqref{12.13.26}, and noting that $x_2^{\alpha+1}=1$ on $\Gamma_2^1$, we obtain \eqref{12.13.23} for finite spectral sums.

  For general energy data, approximate both initial components by their spectral projections. The corresponding solutions converge in $C([0,T];V_0)\cap C^1([0,T];H)$. Applying the established estimate to differences shows that their normal derivatives form a Cauchy sequence in $L^2(0,T;U_{\alpha+1})$. Its limit defines the generalized normal derivative independently of the approximation, and passage to the limit proves the estimate.

  For clarity, this trace also satisfies a space-time Green identity.
  For $\zeta\in C_c^1(0,T;V)$, \eqref{12.13.15} applied to the finite
  sums and integration by parts in time give, in the limit,
  \begin{equation*}
    \int_0^T \bigl[a(\phi,\zeta)-(\phi_t,\zeta_t)_H\bigr]\,dt
    =\int_0^T\int_\Ga
    (\ga_\Ga^{\beta_*}\zeta)\,w\f{\pt\phi}{\pt\nu}\,dS\,dt .
  \end{equation*}
  Indeed, $w\f{\pt\phi}{\pt\nu}\in L^2(0,T;U_{-\beta_*})$ by
  \eqref{12.13.23}. The density established in Lemma~\ref{12.13.L1}
  gives uniqueness in this identity. For data in $\mcH_2$, convergence
  of the spectral projections in $C([0,T];H_2)$ for the displacement,
  together with \eqref{12.13.13}, identifies this trace with the
  ordinary local normal derivative.
\end{proof}

\subsection{Admissibility by duality}\label{S5.2}

Corollary~\ref{12.13.C1} gives, for $v\in H_2$,
\begin{equation*}
 D_{\beta_*}^*\mcA_0v=-x_2\f{\pt v}{\pt\nu},\qquad
 \|D_{\beta_*}^*\mcA_0v\|_{U_{\beta_*}}^2
 =\int_\Ga x_2^{\al+1}\left|\f{\pt v}{\pt\nu}\right|^2\,dS .
\end{equation*}
For solutions with finite spectral data put
\begin{equation}\label{12.13.42}
 \mathcal O\phi=D_{\beta_*}^*\mcA_0\phi=-x_2\f{\pt\phi}{\pt\nu} .
\end{equation}
By Theorem~\ref{12.13.T1},
\begin{equation}\label{12.13.27}
 \|\mathcal O\phi\|_{L^2(0,T;U_{\beta_*})}^2
 \leq C_\al(1+T)E_\phi(0).
\end{equation}
Thus $\mathcal O$ extends uniquely to all energy solutions. At this
level $D_{\beta_*}^*\mcA_0\phi$ denotes the extension in space and time.
The expression need not be defined pointwise by operator composition.

Introduce the duality pairing
\begin{equation}\label{12.13.41}
  \mathscr P\big((y,z),(p,q)\big)=\langle z,p\rangle_{H_{-1},H_1}-(y,q)_H.
\end{equation}
It identifies $\mathcal H_1$ isometrically with the dual of $\mathcal H_0$ under the product norms. For $\mathcal H_2=H_2\times H_1$, the extended pairing is
\begin{equation*}
  \mathscr P_{-1}((y,z),(p,q))=
  \langle z,p\rangle_{H_{-2},H_2}-\langle y,q\rangle_{H_{-1},H_1}.
\end{equation*}
It agrees with $\mathscr P$ on $\mathcal H_0\times\mathcal H_2$.
The matrix in Section~\ref{S4.2} has determinant one. It preserves
the pairing $zp-yq$ of the two modal vectors $(y,z)$ and $(p,q)$.
Summing first on finitely many modes and then using density gives
\begin{equation}\label{pair:group}
 \mathscr P_{-1}(S_{-1}(t)Y,p)
 =\mathscr P_{-1}(Y,S_2(-t)p)
 \qquad(Y\in\mcH_{-1},\ p\in\mcH_2).
\end{equation}

\begin{theorem}\label{12.13.T2}
  The operator $\mathfrak B_{\beta_*}$ is $L^2$-admissible for the group $S(t)$ on $\mathcal H_0$. More precisely, for $u\in L^2(0,T;U_{\beta_*})$,
  \begin{equation}\label{12.13.28}
    \left\|\int_0^T S_{-1}(T-r)\mathfrak B_{\beta_*}u(r)\,dr\right\|_{\mathcal H_0}
    \leq C\sqrt{1+T}\,\|u\|_{L^2(0,T;U_{\beta_*})}.
  \end{equation}
\end{theorem}
\begin{proof}
  Denote the integral, initially in $\mathcal H_{-1}$, by $K_Tu$.
  For finite spectral terminal data $p=(p^0,p^1)$, let $\phi_p$
  solve the homogeneous equation in \eqref{12.13.22} with
  $(\phi_p(T),\phi_{p,t}(T))=p$.
  By \eqref{pair:group}, \eqref{12.13.17} and \eqref{12.13.16},
  \begin{equation*}
    \begin{split}
      \mathscr P_{-1}(K_Tu,p)
      &=\int_0^T\mathscr P_{-1}(\mathfrak B_{\beta_*}u(r),
      (\phi_p(r),\phi_{p,t}(r)))\,dr=\int_0^T\langle\widetilde{\mathcal A}_0D_{\beta_*}u(r),
      \phi_p(r)\rangle_{H_{-2},H_2}\,dr\\
      &=\int_0^T(D_{\beta_*}u(r),\mcA_0\phi_p(r))_H\,dr=\int_0^T(u(r),D_{\beta_*}^*\mathcal A_0\phi_p(r))_{U_{\beta_*}}\,dr.
    \end{split}
  \end{equation*}
  By \eqref{12.13.27} and conservation of energy,
  \begin{equation*}
      |\mathscr P_{-1}(K_Tu,p)|
      \le C_\al\sqrt{1+T}\|u\|_{L^2(0,T;U_{\beta_*})}\|p\|_{\mathcal H_1}.
  \end{equation*}
  Density and duality give a unique element of $\mathcal H_0$
  representing this functional under $\mathscr P$. Since finite
  spectral data separate points of $\mathcal H_{-1}$, this element
  coincides with $K_Tu$. This proves \eqref{12.13.28}.
\end{proof}

\subsection{Well-posedness in the weak state space}\label{S5.3}

\begin{theorem}\label{12.13.T3}
  For $Y^0\in\mathcal H_0$, $f\in L^2(0,T;H)$ and $u\in L^2(0,T;U_{\beta_*})$, the mild solution of \eqref{12.13.21} belongs to $C([0,T];\mathcal H_0)\cap H^1(0,T;\mathcal H_{-1})$ and satisfies
  \begin{equation*}
    \|Y\|_{C([0,T];\mathcal H_0)}\leq C(\|Y^0\|_{\mathcal H_0}+\|f\|_{L^2(0,T;H)}+\|u\|_{L^2(0,T;U_{\beta_*})}),
  \end{equation*}
  where the positive constant $C$ depends only on $\al$ and $T$.
  In particular, $y\in C([0,T];H)\cap C^1([0,T];H_{-1})$ and $y_{tt}\in L^2(0,T;H_{-2})$.
\end{theorem}
\begin{proof}
  The homogeneous and source terms in the mild formula are continuous
  in $\mathcal H_0$. By Theorem~\ref{12.13.T2}, the control term $K_tu$
  belongs to $\mathcal H_0$ for every $t\in[0,T]$, with a uniform bound.
  Set
  \begin{equation*}
    G(t)=\int_0^t S_{-1}(-r)\mathfrak B_{\beta_*}u(r)\,dr
    =S(-t)K_tu\in\mathcal H_0.
  \end{equation*}
  For $0\leq s<t\leq T$, the group property and admissibility give
  \begin{equation*}
    \|G(t)-G(s)\|_{\mathcal H_0}
    \leq C\sqrt{1+t-s}\|u\|_{L^2(s,t;U_{\beta_*})}.
  \end{equation*}
  By absolute continuity of the integral, $G$ is continuous in
  $\mathcal H_0$. Strong continuity of $S(t)$ implies that
  $K_tu=S(t)G(t)$ is continuous in $\mathcal H_0$.
  The asserted uniform estimate follows from admissibility and the
  bounded embedding $H\hookrightarrow H_{-1}$ for the source term.
  Since $\mathfrak A_{-1}:\mathcal H_0\to\mathcal H_{-1}$ is bounded,
  the distributional evolution equation implies
  $Y_t\in L^2(0,T;\mathcal H_{-1})$.
  Its first component gives $y_t=z$ in $H_{-1}$. Continuity of $z$
  yields the asserted differentiability, and its second component
  implies $y_{tt}\in L^2(0,T;H_{-2})$.
  Uniqueness follows from uniqueness of the extrapolation-space mild
  solution.
\end{proof}

The displacement in Theorem~\ref{12.13.T3} also has a direct
transposition characterization. For every $\zeta\in C^2([0,T];H_2)$
with $\zeta(T)=\zeta_t(T)=0$,
\begin{equation}\label{12.13.45}
 \begin{split}
  \int_0^T (y,\zeta_{tt}+\mcA_0\zeta)_H\,dt
  &=\int_0^T(f,\zeta)_H\,dt
    -\int_0^T\int_\Ga u w\f{\pt\zeta}{\pt\nu}\,dS\,dt\\
  &\quad+\langle y^1,\zeta(0)\rangle_{H_{-1},H_1}
           -(y^0,\zeta_t(0))_H .
 \end{split}
\end{equation}
Indeed, test the second component of \eqref{12.13.21} against
$\zeta$, use \eqref{12.13.20}, and integrate by parts twice in time.
The regularity in Theorem~\ref{12.13.T3} justifies the endpoint terms.
Conversely, functions of the form $\zeta_{tt}+\mcA_0\zeta$ include
all finite spectral sums with smooth time coefficients, by solving
the scalar forced oscillators with zero terminal data. These sums
are dense in $L^2(Q)$, so \eqref{12.13.45} determines $y$ uniquely.
This specifies the meaning of both Dirichlet conditions in
\eqref{12.12.1} for general controls.

\begin{remark}
  For $\beta<\beta_*$ define $D_\beta$ by restricting $D_{\beta_*}$
  to $U_\beta\hookrightarrow U_{\beta_*}$. The admissibility estimate
  then follows by restriction. For $\beta_*<\beta\leq\al$, the
  elliptic lifting in Lemma~\ref{12.13.L3} alone does not settle
  wave admissibility. No optimality of $\beta_*$ for this latter
  property is asserted.
\end{remark}

\section{Hilbert uniqueness method and boundary controllability}\label{S6}

Throughout this section, let $\beta_*=\alpha-1$ and set
$\mathcal U_T=L^2(0,T;U_{\beta_*})$.

\subsection{The control and observation operators}\label{S6.1}

By Theorems~\ref{12.13.T2} and \ref{12.13.T3}, the endpoint control operator
\begin{equation}\label{12.13.29}
  K_Tu=\int_0^T S_{-1}(T-r)\mathfrak B_{\beta_*}u(r)\,dr
\end{equation}
belongs to $\mathcal L(\mathcal U_T,\mathcal H_0)$.
For any $p=(p^0,p^1)\in\mcH_1$, let $\phi_p$
be the energy solution of the adjoint equation
\eqref{12.13.22} with terminal data
\begin{equation*}
  \phi_p(T)=p^0,\quad
  \pt_t\phi_p(T)=p^1.
\end{equation*}
We define the observation operator
\begin{equation*}
  \mcO_T:\mcH_1\ra\mcU_T
\end{equation*}
by $\mcO_Tp=\mcO\phi_p$, where $\mcO$ is defined in \eqref{12.13.42}.
By \eqref{12.13.42}, Theorem~\ref{12.13.T1}
and the conservation of energy, we have
\begin{equation*}
  \mcO_Tp=-x_2\f{\pt\phi_p}{\pt\nu},
\end{equation*}
and
\begin{equation}\label{12.13.43}
  \|\mcO_Tp\|_{\mcU_T}
  \leq C\sqrt{1+T}\|p\|_{\mcH_1},  \text{ for all }p\in\mcH_1.
\end{equation}
For $p\in\mcH_2$ we have $\mathcal O_Tp=D_{\beta_*}^*\mathcal A_0\phi_p$
in the ordinary operator sense.

\begin{lemma}\label{12.13.L4}
  For every $u\in\mathcal U_T$ and $p\in\mathcal H_1$,
  \begin{equation}\label{12.13.32}
    \mathscr P(K_Tu,p)=(u,\mathcal O_T p)_{\mathcal U_T},
  \end{equation}
  where $\ms{P}$ is defined in \eqref{12.13.41}.
\end{lemma}

\begin{proof}
For finite spectral terminal data the computation in
Theorem~\ref{12.13.T2} gives
\begin{equation*}
 \mathscr P(K_Tu,p)=\mathscr P_{-1}(K_Tu,p)
 =\int_0^T(u(r),D_{\beta_*}^*\mcA_0\phi_p(r))_{U_{\beta_*}}\,dr
 =(u,\mcO_Tp)_{\mcU_T}.
\end{equation*}
Now use density of finite spectral data in $\mcH_1$, the boundedness
of $K_T$ and \eqref{12.13.43} to pass to general $p$.
\end{proof}

\subsection{The HUM operator}\label{S6.2}

Define
\begin{equation}\label{12.13.33}
  \Lambda_T=K_T\mathcal O_T \in
  \mathcal L(\mathcal H_1,\mathcal H_0).
\end{equation}
\begin{proposition}\label{12.13.P2}
  The operator $\Lambda_T$ is symmetric and nonnegative with respect to
  $\mathscr P$. More precisely, for all $p,q\in\mathcal H_1$,
  \begin{equation}\label{12.13.34}
    \begin{split}
      \mathscr P(\Lambda_Tp,q)
      &=(\mathcal O_T p,\mathcal O_T q)_{\mathcal U_T}=\int_0^T\int_\Gamma x_2^{\alpha+1}
      \frac{\partial\phi_p}{\partial\nu}
      \frac{\partial\phi_q}{\partial\nu}\,dS\,dt.
    \end{split}
  \end{equation}
  Moreover, $\ker\Lambda_T=\ker\mathcal O_T $.
\end{proposition}
\begin{proof}
  The identity follows from \eqref{12.13.32} with
  $u=\mathcal O_T p$, since $\beta_*+2=\alpha+1$.
  In particular, $\mathscr P(\Lambda_Tp,p)=\|\mathcal O_T p\|_{\mathcal U_T}^2$.
  This proves symmetry, nonnegativity and the asserted kernel identity.
\end{proof}

For prescribed initial and target states $Y^0,Y^T\in\mathcal H_0$ and
$f\in L^2(0,T;H)$, set
\begin{equation}\label{12.13.35}
  d=Y^T-S(T)Y^0-\int_0^T S(T-r)F(r)\,dr,
  \mbox{ with } F=(0,f)^\top.
\end{equation}
By the mild formulation of \eqref{12.13.21}, the terminal condition
$Y(T)=Y^T$ is equivalent to $K_Tu=d$. Exact controllability means
that every $d\in\mcH_0$ can be attained. Approximate controllability
means that for each $d\in\mcH_0$ and each $\e >0$ some
$u\in\mcU_T$ satisfies $\|K_Tu-d\|_{\mcH_0}<\e $.

\subsection{Exact and approximate boundary controllability}\label{S6.3}

\begin{theorem}\label{12.13.T4}
  For fixed $\al$ and $T>0$ the following assertions are equivalent.
  \begin{enumerate}
  \item System \eqref{12.13.21} with $\beta=\beta_*$ is exactly
  controllable in $\mcH_0$ at time $T$.
  \item There is $c_T>0$, possibly depending on $\al$, such that
  for every $p\in\mcH_1$
  \begin{equation}\label{12.13.36}
    c_T\|p\|_{\mathcal H_1}^2\leq
    \int_0^T\int_\Gamma x_2^{\alpha+1}
    \left|\f{\pt\phi_p}{\pt\nu}\right|^2\,dS\,dt .
  \end{equation}
  \item $\Lambda_T$ is a bounded isomorphism from $\mcH_1$ onto $\mcH_0$.
  \end{enumerate}
  If these conditions hold, the unique minimum-norm control is
  \begin{equation}\label{12.13.37}
    u=\mathcal O_T \Lambda_T^{-1}d .
  \end{equation}
\end{theorem}

\begin{proof}
\emph{(1) implies (2).}
If $K_T$ is onto, the open mapping theorem gives, for each
$d\in\mcH_0$, a preimage $u$ with
$\|u\|_{\mcU_T}\le C_{\al,T}\|d\|_{\mcH_0}$.
By the duality identity \eqref{12.13.32},
\begin{equation*}
 |\mathscr P(d,p)|=|(u,\mcO_Tp)_{\mcU_T}|
 \le C_{\al,T}\|d\|_{\mcH_0}\|\mcO_Tp\|_{\mcU_T}.
\end{equation*}
Taking the supremum over $\|d\|_{\mcH_0}=1$ and using the isometric
identification given by \eqref{12.13.41} proves \eqref{12.13.36}.

\emph{(2) implies (3).}
Equations \eqref{12.13.34} and \eqref{12.13.43} show that the
form $(p,q)\mapsto\mathscr P(\Lambda_Tp,q)$ is bounded.
Its coercivity follows from \eqref{12.13.36}.
For each $d\in\mcH_0$, Lax-Milgram yields a unique $p\in\mcH_1$
such that $\mathscr P(\Lambda_Tp,q)=\mathscr P(d,q)$ for all
$q\in\mcH_1$, with $\|p\|_{\mcH_1}\le c_T^{-1}\|d\|_{\mcH_0}$.
Nondegeneracy of the pairing gives $\Lambda_Tp=d$.

\emph{(3) implies (1).}
Since $\Lambda_T=K_T\mcO_T$, the control in \eqref{12.13.37}
satisfies $K_Tu=d$. Every other such control is $u+k$ with
$k\in\ker K_T$. By \eqref{12.13.32}, $(u,k)_{\mcU_T}=0$, so
$\|u+k\|_{\mcU_T}^2=\|u\|_{\mcU_T}^2+\|k\|_{\mcU_T}^2$.
This proves the minimum-norm assertion as well.
\end{proof}

\begin{theorem}\label{12.13.T5}
  The following assertions are equivalent.
  \begin{enumerate}
    \item The system is approximately controllable in $\mathcal H_0$ at time $T$.
    \item $\ker\mathcal O_T =\{0\}$.
    \item $\ker\Lambda_T=\{0\}$.
    \item $\overline{\operatorname{Ran}\Lambda_T}^{\mathcal H_0}=\mathcal H_0$.
  \end{enumerate}
\end{theorem}

\begin{proof}
  Approximate controllability is equivalent to density of $\operatorname{Ran}K_T$.
  By \eqref{12.13.32}, its annihilator under $\mathscr P$ is precisely
  $\ker\mathcal O_T $. The Hahn-Banach theorem proves the
  equivalence of the first two assertions. Proposition~\ref{12.13.P2}
  proves the equivalence of the second and third. By symmetry of
  $\Lambda_T$, the annihilator of its range is its kernel, proving the
  remaining equivalence.
\end{proof}

\subsection{Regularized HUM and approximate controls}\label{S6.4}

Let $R:\mathcal H_1\to\mathcal H_0$ be the Riesz isomorphism associated
with the pairing $\mathscr P$, defined by
\begin{equation*}
  \mathscr P(Rp,q)=(p,q)_{\mathcal H_1}.
\end{equation*}
Explicitly, $R(p^0,p^1)=(-p^1,\widetilde{\mathcal A}_0p^0)$, i.e., $R=-\mf{A}$, where the
second component is the form realization in $H_{-1}$. The Hilbert
scale norms give $\|Rp\|_{\mcH_0}=\|p\|_{\mcH_1}$.
For $\e >0$, define
\begin{equation}\label{12.13.38}
  J_\e (p)=\frac12\|\mathcal O_T p\|_{\mathcal U_T}^2
  +\frac{\e }{2}\|p\|_{\mathcal H_1}^2-\mathscr P(d,p).
\end{equation}

\begin{theorem}\label{12.13.T6}
  For every $\e >0$, the functional $J_\e $ admits a unique
  minimizer $p_\e \in\mathcal H_1$. The control
  $u_\e =\mathcal O_T p_\e $ satisfies
  \begin{equation}\label{12.13.39}
    d-K_Tu_\e =\e  Rp_\e .
  \end{equation}
  Let $Y_\e $ be the solution with initial state $Y^0$,
  source $f$ and control $u_\e $.
  If the system is approximately controllable, then
  \begin{equation}\label{12.13.40}
    \lim_{\e \to0^+}\|Y_\e (T)-Y^T\|_{\mathcal H_0}=0.
  \end{equation}
\end{theorem}

\begin{proof}
  The Euler equation of $J_\e $ is
  \begin{equation*}
    (\mathcal O_T p_\e ,\mathcal O_T q)_{\mathcal U_T}
    +\e (p_\e ,q)_{\mathcal H_1}=\mathscr P(d,q),
    \mbox{ for all } q\in\mathcal H_1.
  \end{equation*}
  The bilinear form on the left is coercive with constant $\e $.
  Lax-Milgram and strict convexity give the unique minimizer. The Euler
  equation is equivalent to $(\Lambda_T+\e  R)p_\e =d$,
  which proves \eqref{12.13.39}.

To prove convergence, put $L_T=R^{-1}\Lambda_T$ and $g=R^{-1}d$.
  The operator $L_T$ is bounded, self-adjoint and nonnegative on
  $\mathcal H_1$. Thus
  \begin{equation*}
    p_\e =(L_T+\e  I)^{-1}g,
    \quad
    \|d-K_Tu_\e \|_{\mathcal H_0}
    =\|\e (L_T+\e  I)^{-1}g\|_{\mathcal H_1}.
  \end{equation*}
  By the spectral theorem, $\e (L_T+\e  I)^{-1}$ converges
  strongly to the orthogonal projection onto $\ker L_T$ as
  $\e \to0^+$. Indeed, the scalar multipliers
  $\f{\e}{ \lambda+\e }$ are bounded by one and converge to
  the indicator of $\{0\}$ on the nonnegative spectrum.
  Under approximate controllability, Theorem~\ref{12.13.T5} gives
  $\ker L_T=\{0\}$. Consequently the terminal error tends to zero,
  proving \eqref{12.13.40}.
\end{proof}

\begin{remark}
  The argument gives the more general limit
  \begin{equation*}
    d-K_Tu_\e \ \ra\
    R\,P_{\ker\mcO_T}R^{-1}d \text{ in }\mcH_0 ,
  \end{equation*}
  where $P_{\ker\mcO_T}$ is the orthogonal projection in $\mcH_1$.
  In particular, if the range of $K_T$ is dense and $d$ lies outside
  that range, then $\|u_\e \|_{\mcU_T}\to\infty$.
  Otherwise a bounded subsequence would have a weakly convergent
  subsequence whose limit $u$ satisfies $K_Tu=d$ by
  \eqref{12.13.40}.
\end{remark}

\section{Boundary controllability on the square}\label{S7}

We now apply the two criteria of Section~\ref{S6}.  The distinction between an injective observation and
an observation bounded below is decisive for this equation.

\subsection{Concentration near the degenerate edge}\label{S7.1}

\begin{theorem}\label{12.14.T1}
For each $0<\al<1$ there is a sequence $p_n\in\mcH_1$ of norm one
such that for every $T>0$
\begin{equation}\label{12.14.1}
 \|\mcO_Tp_n\|_{\mcU_T}^2\leq \f{C_\al T}{n}.
\end{equation}
Consequently, \eqref{12.12.1} with controls in $\mcU_T$ is not
exactly controllable in $\mcH_0$ at any finite time.
\end{theorem}

\begin{proof}
	We prove this theorem by four steps. 
	
\emph{Step 1}. Separated eigenfunctions.

Write  $e_n(x_1)=\sqrt2\sin(n\pi x_1)$.
Use the space $W_0$ of Lemma~\ref{12.13.L2}. Let $v_n$ be an
$L^2(0,1)$-normalized minimizer of
\begin{equation*}
 \lambda_n=
 \min_{z\in W_0, \|z\|_{L^2(0,1)}=1}
       \int_0^1 x_2^\al\bigl(|z'|^2+(n\pi)^2|z|^2\bigr)\,dx_2 .
\end{equation*}
Hence, 
\begin{equation}\label{12.14.2}
 -(x_2^\al v_n')'+(n\pi)^2x_2^\al v_n=\lambda_n v_n,\quad v_n(0)=v_n(1)=0 .
\end{equation}
Thus $\Phi_n=e_n v_n\in D(\mcA_0)$, $\mcA_0\Phi_n=\lambda_n\Phi_n$
and $\|\Phi_n\|_H=1$. Here $\lambda_n$ indexes the first vertical
eigenvalue for horizontal frequency $n$, independently of the
ordering in Remark~\ref{12.13.R3}.

The splitting estimate \eqref{12.13.6} gives the lower bound in
\begin{equation}\label{12.14.3}
 c_\al (n\pi)^{2-\al}\leq \lambda_n\leq C_\al (n\pi)^{2-\al}.
\end{equation}
For the upper bound, choose a fixed $\psi\in C_c^\iy(0,1)$ of unit
$L^2$ norm, extended by zero, and use $(n\pi)^\f{1}{2}\psi(n\pi x_2)$ in the
minimum. Both terms in the energy scale as $(n\pi)^{2-\al}$.

\emph{Step 2}. A moment estimate.

Testing \eqref{12.14.2} by $x_2^{2-\al}v_n$ is legitimate since the
factor has bounded derivative and preserves $W_0$. The cross term is
$(2-\al)\int_0^1x_2 v_n'v_n\,dx_2=-\f{2-\al}{2}$ by normalization and the
endpoint conditions. Hence
\begin{equation*}
 M:=\int_0^1 x_2^2\bigl(|v_n'|^2+(n\pi)^2|v_n|^2\bigr)\,dx_2
   =\lambda_n\int_0^1 x_2^{2-\al}|v_n|^2\,dx_2+\frac{2-\al}{2}.
\end{equation*}
With $\theta=\f{2-\al}{2}\in(0,1)$, H\"older's inequality for the
probability measure $|v_n|^2\,dx_2$ and \eqref{12.14.3} give
\begin{equation*}
 M\le C_\al (n\pi)^{2-\al}
       \left(\int_0^1 x_2^2|v_n|^2\,dx_2\right)^\theta+\theta
   \le C_\al M^\theta+\theta .
\end{equation*}
Thus $M\le C_\al$ uniformly in $n$. In particular,
$\int_0^1x_2^2|v_n|^2\,dx_2\le C_\al (n\pi)^{-2}$.

\emph{Step 3}. The two vertical edges and the top edge.

On the vertical edges $\lvert e_n'(j)\rvert^2=2(n\pi)^2$ for $j=0,1$.
A second application of H\"older's inequality, using $\al+1<2$,
yields
\begin{equation*}
	\begin{split} 
 \sum_{j=0}^1\int_{\Ga_1^j}x_2^{\al+1}\left|\f{\pt\Phi_n}{\pt\nu}\right|^2\,dS
 &=4(n\pi)^2\int_0^1 x_2^{\al+1}|v_n|^2\,dx_2\\
 &\leq 4(n\pi)^2\left(\int_0^1x_2^2|v_n|^2\,dx_2\right)^{\f{\al+1}{2}}
 \leq C_\al (n\pi)^{1-\al}.
 \end{split} 
\end{equation*}
For the top edge take $\chi\in C^\iy([0,1])$ vanishing on $[0,\f{1}{2}]$
with $\chi(1)=1$. Multiply \eqref{12.14.2} by $2\chi v_n'$ and
integrate by parts on the nondegenerate interval. Since $v_n(1)=0$,
\begin{align*}
 |v_n'(1)|^2
 &=\int_\f{1}{2}^1
   \bigl(\chi' x_2^\al-\chi\al x_2^{\al-1}\bigr)|v_n'|^2\,dx_2
   +\int_\f{1}{2}^1\bigl(\lambda_n\chi'-(n\pi)^2(x_2^\al\chi)'\bigr)|v_n|^2\,dx_2\\
 &\le C_\al\int_\f{1}{2}^1 (|v_n'|^2+(n\pi)^2|v_n|^2)\,dx_2
 \le 4C_\al M\le C_\al .
\end{align*}
Here we used $\lambda_n\leq C_\al (n\pi)^2$. This bounds the squared
$L^2$ norm of $\f{\pt\Phi_n}{\pt \nu}$ on $\Ga_2^1$.

\emph{Step 4}. Normalization.

Choose $p_n=(\lambda_n^{-\f{1}{2}}\Phi_n,0)$. Then
$\|p_n\|_{\mcH_1}=1$ and
\begin{equation*}
 \phi_{p_n}(t)=\lambda_n^{-\f{1}{2}}
     \cos\bigl(\sqrt{\lambda_n}(t-T)\bigr)\Phi_n .
\end{equation*}
Combining the two boundary estimates with \eqref{12.14.3} and \eqref{12.13.34}  gives
\begin{equation*}
 \|\mcO_Tp_n\|_{\mcU_T}^2
 \leq \frac{C_\al T}{\lambda_n}\bigl((n\pi)^{1-\al}+1\bigr)
 \leq \frac{C_\al T}{n\pi}.
\end{equation*}
This proves \eqref{12.14.1} and contradicts \eqref{12.13.36}
for every fixed $T>0$. Theorem~\ref{12.13.T4} completes the proof.
\end{proof}

\begin{remark}\label{rem:otherweights}
The same sequence also rules out the reverse estimate with weight
$x_2^{2\al-\beta}$ for any $\beta<\al$. Indeed, put
$b=\min\{2,2\al-\beta\}>\al$. The moment estimate gives
$\int_0^1x_2^{2\al-\beta}|v_n|^2\,dx_2\le C_\al (n\pi)^{-b}$.
After normalization the lateral contribution is
$O(T(n\pi)^{\al-b})$, and the top contribution is $O(\f{T}{\lambda_n})$.
This includes the unweighted control norm ($\beta=0$), whose dual
observation is the negative conormal derivative. The argument concerns the
lower estimate on smooth-in-time eigenmodes. It does not establish
an upper observation bound for these other weights.
\end{remark}

\subsection{Approximate controllability from the top edge}\label{S7.2}

\begin{theorem}\label{12.14.T2}
Let
\begin{equation*}
 L=\int_0^1 s^{-\f{\al}{2}}\,ds=\frac{2}{2-\al}.
\end{equation*}
If $T\geq 2L$, every energy solution of \eqref{12.13.22} with
$\f{\pt\phi}{\pt\nu}=0$ on $\Ga_2^1\times(0,T)$ has zero initial data.
Consequently, \eqref{12.12.1} is approximately controllable in
$\mcH_0$ using only controls supported on the upper edge. The full
three-edge control operator has dense, nonclosed range.
\end{theorem}

\begin{proof}
Approximate $\phi$ by homogeneous solutions $\phi^m$ with finite
spectral data. We have $\phi^m\to\phi$ in
$C([0,T];V_0)\cap C^1([0,T];H)$, and Theorem~\ref{12.13.T1} gives
\begin{equation}\label{12.14.4}
 \pt_{x_2}\phi^m(\cdot,1,\cdot)\ra 0 \text{ strongly in }L^2((0,1)\times(0,T)).
\end{equation}
Fix $n\geq1$,  and set
\begin{equation*}
 z_m(x_2,t)=\int_0^1 \phi^m(x_1,x_2,t)e_n(x_1)\,dx_1 .
\end{equation*}
Projection as in Lemma~\ref{12.13.L2} gives
\begin{equation}\label{12.14.6}
 (z_m)_{tt}-\pt_{x_2}\left(x_2^\al\pt_{x_2}z_m\right)+(n\pi)^2x_2^\al z_m=0,\quad
 z_m(1,t)=0 .
\end{equation}
The modal equation for each projected eigenfunction gives smoothness
up to $x_2=1$ on every strip $x_2\geq\delta>0$. By \eqref{12.13.44}, the
derivative $(\pt_{x_2}z_m)(1,t)$ equals the corresponding sine coefficient
of the top trace in \eqref{12.14.4}.

We use the travel time from the top boundary as a new spatial
coordinate and set
\begin{equation*}
	r=\int_{x_2}^1\sigma^{-\f{\al}{2}}\,d\sigma,
	\quad Z_m(r,t)=z_m(x_2(r),t),\quad 0\le r<L,
\end{equation*}
where $L=\f{2}{2-\al}$.
Since $\f{\df r}{\df x_2}=-x_2^{-\f{\al}{2}}$,
we have
\begin{equation*}
	\pt_{x_2}(x_2^\al\pt_{x_2}z_m)
	=(Z_m)_{rr}
	-\frac{\al}{2}x_2^{\f{\al}{2}-1}(Z_m)_r.
\end{equation*}
Consequently, the equation \eqref{12.14.6} becomes
\begin{equation}\label{12.14.5}
	(Z_m)_{rr}-(Z_m)_{tt}
	=\frac{\al}{2}[x_2(r)]^{\f{\al}{2}-1}(Z_m)_r
	+(n\pi)^2[x_2(r)]^\al Z_m.
\end{equation}
Fix $R\in(0,L)$. Since $T\geq2L$, we have $R<T/2$.
Both coefficients in \eqref{12.14.5} are bounded on $[0,R]$,
with bounds depending only on $\al,n,R$. Regarding $r$ as
the evolution variable, we define
\begin{equation*}
 F_m(r)=\frac12\int_r^{T-r}
       \left(|(Z_m)_r|^2(r,t)+|(Z_m)_t|^2(r,t)+|Z_m|^2(r,t)\right)\,dt,
       \quad 0\le r\le R .
\end{equation*}
Differentiation and integration by parts in $t$ give
\begin{align*}
 F_m'(r)
 &=\int_r^{T-r} (Z_m)_r\left((Z_m)_{rr}-(Z_m)_{tt}+Z_m\right)\,dt\\
 &\quad-\tfrac12\left[\left((Z_m)_r-(Z_m)_t\right)^2+Z_m^2\right](r,T-r)
       -\tfrac12\left[\left((Z_m)_r+(Z_m)_t\right)^2+(Z_m)^2\right](r,r)\\
 &\le C_{\al,n,R}F_m(r).
\end{align*}
At $r=0$, both $Z_m$ and $(Z_m)_t$ vanish, while
$(Z_m)_r(0,t)=-(z_m)_{x_2}(1,t)$. Hence
\begin{equation*}
	F_m(0)=\frac12\int_0^T|(z_m)_{x_2}(1,t)|^2\,dt
	\ra 0
\end{equation*}
by \eqref{12.14.4}. Gronwall's inequality yields
\begin{equation*}
	\sup_{0\le r\le R}F_m(r)
	\le e^{C_{\al,n,R}R}F_m(0)\ra 0\quad\text{as }m\to\infty.
\end{equation*}
Here $n$ and $R$ are fixed, and the constant $C_{\al,n,R}$
is independent of the approximation index $m$.
No bound uniform in $n$ or as $R\uparrow L$ is required.

Let $z$ denote the sine projection of $\phi$ onto $e_n$.
Since $(R,T-R)\subset(r,T-r)$ for every $r\in[0,R]$,
we have
\begin{equation*}
	\int_0^R\int_R^{T-R}
	\left(|Z_m|^2+|(Z_m)_t|^2\right)\,dt\,dr
	\leq 2R\sup_{0\leq r\leq R}F_m(r)\ra0.
\end{equation*}
Changing back to the original spatial variable $x_2$,
we obtain
\begin{equation*}
	z_m\ra0,\quad (z_m)_t\ra0 \text{ strongly in }
	L^2((x_2(R),1)\times(R,T-R)).
\end{equation*}
By convergence of the energy solutions, the limits
are $z$ and $z_t$, respectively. Since both are
continuous in time with values in $L^2(0,1)$, it follows
that
\begin{equation*}
	z\left(\cdot,\f{T}{2}\right)=z_t\left(\cdot,\f{T}{2}\right)=0 \text{ in }L^2(x_2(R),1).
\end{equation*}
Letting $R\uparrow L$ and noting that $x_2(R)\downarrow0$,
we obtain
\begin{equation*}
	z\left(\cdot,\f{T}{2}\right)=z_t\left(\cdot,\f{T}{2}\right)=0 \text{ in }L^2(0,1).
\end{equation*}
This argument remains valid at the critical time $T=2L$,
since for every fixed $R<L$, the interval $(R,T-R)$
contains $\f{T}{2}$ in its interior.
Since $n$ is arbitrary, completeness of the sine basis
yields
\begin{equation*}
	\phi\left(\cdot,\f{T}{2}\right)=\pt_t\phi\left(\cdot,\f{T}{2}\right)=0.
\end{equation*}
Uniqueness of the wave evolution then gives $\phi=0$.

Extension by zero embeds the top-edge control space isometrically
in $\mcU_T$. By \eqref{12.13.32}, the annihilator of the resulting
reachable set consists exactly of terminal data with zero top
observation. We have proved that this annihilator is trivial. The
range is therefore dense, and Theorem~\ref{12.14.T1} shows that
even the full range is proper and hence nonclosed. We prove the theorem. 
\end{proof}

\begin{remark}
For $T\ge \f{4}{2-\al}$, Theorem~\ref{12.13.T6} now gives a convergent
approximation of every target state. The coefficient
$(n\pi)^2[x_2(r)]^\al$ in \eqref{12.14.5} grows with the horizontal frequency. The
qualitative argument therefore remains consistent with the sequence
in Theorem~\ref{12.14.T1}.
\end{remark}

\section{A restriction on multiplier fields}\label{S8}

The spectral argument in Theorem~\ref{12.14.T1} is independent of
the choice of multiplier. We close by explaining which pointwise
conditions on a classical multiplier are incompatible in this
geometry. In this section alone we allow $0<\al<2$.

\begin{proposition}\label{12.14.P1}
  Let $\Om=(0,1)^2$, $\al\in(0,2)$, and
  $A=x_2^\al I_2$. Then there exists no vector
  field $m\in C^1(\overline{\Om};\mathbb{R}^2)$
  satisfying simultaneously
  \begin{equation*}
    m^TA^{-1}m\leq C
  \end{equation*}
  and
  \begin{equation*}
    (Dm) A+A(Dm)^T-(m\cdot\nabla)A
    \geq c_0 A
  \end{equation*}
  for some positive constants $C$ and $c_0$.
\end{proposition}

\begin{proof}
  Suppose, by contradiction, that such a vector
  field $m=(m_1,m_2)$ exists. The first inequality
  implies
  \begin{equation}\label{12.14.7}
    |m(x)|^2\leq Cx_2^\al.
  \end{equation}
  Consequently,
  \begin{equation*}
    m(x_1,0)=0,\quad
    \pt_{x_1}m_1(x_1,0)=0.
  \end{equation*}
  On the other hand, the second inequality gives
  \begin{equation*}
    Dm+(Dm)^T
    -\al\f{m_2}{x_2}I_2
    \geq c_0I_2.
  \end{equation*}
  In particular,
  \begin{equation*}
    \begin{cases}
      2\pt_{x_1}m_1
      -\al\f{m_2}{x_2}\geq c_0,\\[1mm]
      2\pt_{x_2}m_2
      -\al\f{m_2}{x_2}\geq c_0.
    \end{cases}
  \end{equation*}
  Since $m\in C^1(\overline{\Om};\mathbb{R}^2)$
  and $m_2(x_1,0)=0$ by \eqref{12.14.7}, we have
  \begin{equation*}
    \lim_{x_2\ra0^+}\f{m_2(x_1,x_2)}{x_2}
    =\pt_{x_2}m_2(x_1,0).
  \end{equation*}
  Passing to the limit as $x_2\ra0^+$ yields
  \begin{equation*}
    \begin{cases}
      -\al\pt_{x_2}m_2(x_1,0)\geq c_0,\\
      (2-\al)\pt_{x_2}m_2(x_1,0)\geq c_0.
    \end{cases}
  \end{equation*}
  Since $\al\in(0,2)$ and $c_0>0$, these two
  inequalities are incompatible.
\end{proof}

\begin{remark}\label{12.14.R1}
To compare the two conditions in Proposition~\ref{12.14.P1}, consider
the following matrices on bounded domains, away from their zero sets.
For coordinate powers we take nonnegative coordinates in the
degenerate directions and $0\leq\al_i<2$.
\begin{equation*}
\begin{array}{ll}
 \text{\rm (i)}& A=\operatorname{diag}(1,x_2^\al), \\
 \text{\rm (ii)}& A=\operatorname{diag}(x_1^{\al_1},x_2^{\al_2}),\\
 \text{\rm (iii)}& A=\operatorname{diag}(x_1^{\al_1},\ldots,x_N^{\al_N}),\\
 \text{\rm (iv)}& A=|x|^\al I_N,\\
 \text{\rm (v)}& A=x_2^\al I_2,\\
 \text{\rm (vi)}& A=\dist(x,L_0)^\al I_N .
\end{array}
\end{equation*}
Here $L_0$ is a nontrivial closed line segment in the interior of the
domain, with $N\ge2$. 

In (i)-(iii), put $m=x$, taking $\al_i=0$ in
the nondegenerate directions. Then
\begin{equation*}
	m^TA^{-1}m=\sum_{i=1}^N|x_i|^{2-\al_i},
\end{equation*}
and
\begin{equation*}
	\begin{split}
		&(Dm)A+A(Dm)^T-(m\cdot\nabla)A=\operatorname{diag}\bigl(
		(2-\al_1)x_1^{\al_1},\ldots,
		(2-\al_N)x_N^{\al_N}\bigr)\geq(2-\al_*)A,
	\end{split}
\end{equation*}
where $\al_*=\max_{1\leq i\leq N}\al_i<2$.
Since the domain is bounded, $m^TA^{-1}m$ is
bounded. Thus both conditions in
Proposition~\ref{12.14.P1} are satisfied. See \cite{Yang2}.

For (iv), $m=x$ gives $m^TA^{-1}m=|x|^{2-\al}$ and the second
expression equals $(2-\al)A$. These are pointwise interior
conditions. A boundary observability argument must also control the
boundary terms for the chosen geometry. See \cite{Yang3}. 

In (v) the weight vanishes even in the direction tangent to the
degenerate edge. The bound on $m^TA^{-1}m$ forces $m$ to vanish
along that entire edge, leading to the contradiction in
Proposition~\ref{12.14.P1}. 

The same local obstruction holds in
(vi). Indeed, fix a relative interior point $\xi$ of $L_0$, a unit
tangent $\tau$ and a unit normal $e$. The first inequality forces
$m=0$ on $L_0$ and hence $\pt_\tau m(\xi)=0$. At $\xi+re$ for
small $r>0$, the distance equals $r$ and its gradient is $e$.
Evaluate the second matrix inequality on $\tau$ and $e$, divide
by $r^\al$, and pass to $r\downarrow0$. With
$b=e\cdot\pt_e m(\xi)$, the two inequalities become
$-\al b\ge c_0$ and $(2-\al)b\ge c_0$, which are incompatible.

This calculation excludes $C^1$ fields satisfying both stated
conditions. The conclusion about exact controllability in (v)
uses the independent spectral proof in Section~\ref{S7}.
We draw no conclusion here about controllability or stabilization
in (vi).
\end{remark}

\end{document}